\documentclass[11pt,a4paper]{article}
\usepackage[margin=26mm,top=24mm,bottom=25mm,headheight=14pt]{geometry}
\usepackage{amsmath,amssymb,amsthm}
\input{glyphtounicode}
\usepackage{xcolor}
\definecolor{navy}{RGB}{21,65,104}
\usepackage[colorlinks=true,linkcolor=navy,citecolor=navy,urlcolor=navy,
pdftitle={Global controllability of the Navier-Stokes equations with no-slip walls},
pdfauthor={Feizheng Huang, Zhaobo Liu, Yuesheng Zhuo}]{hyperref}
\usepackage{enumitem,needspace}
\setlist{leftmargin=*,itemsep=2pt,topsep=4pt}
\allowdisplaybreaks[2]
\newtheorem{theorem}{Theorem}
\newtheorem{proposition}[theorem]{Proposition}
\newtheorem{lemma}[theorem]{Lemma}
\newtheorem{corollary}[theorem]{Corollary}

\numberwithin{equation}{section}
\newcommand{\R}{\mathbb R}
\newcommand{\HH}{\mathcal H}
\newcommand{\VV}{\mathcal V}
\newcommand{\EE}{\mathcal E}
\newcommand{\RR}{\mathcal R}
\newcommand{\TT}{\mathcal T}
\newcommand{\NN}{\mathcal N}

\newcommand{\eps}{\varepsilon}
\newcommand{\dd}{\mathrm d}
\newcommand{\Tr}{\operatorname{Tr}}
\newcommand{\supp}{\operatorname{supp}}
\newcommand{\dist}{\operatorname{dist}}
\newcommand{\Div}{\operatorname{div}}
\newcommand{\avg}[1]{\langle #1\rangle}
\newcommand{\Dt}{\partial_t-\nu\Delta}

\newcommand{\norm}[1]{\lVert #1\rVert}

\begin{document}
\begin{center}
{\LARGE\bfseries Global controllability of the Navier--Stokes equations\\[4pt]with no-slip walls\par}
\bigskip
{\large Feizheng Huang,\quad Zhaobo Liu\textsuperscript{*},\quad and\quad Yuesheng Zhuo\par}
\smallskip
{\small Institute for Advanced Study, Shenzhen University, Shenzhen, China\par}
\medskip
{\small\color{navy} 14 December 2026}
\end{center}
\begingroup
\renewcommand{\thefootnote}{\fnsymbol{footnote}}
\footnotetext[1]{Corresponding author. Emails:
\href{mailto:1755064921@qq.com}{\texttt{1755064921@qq.com}} (F.~Huang),
\href{mailto:liuzhaobo@szu.edu.cn}{\texttt{liuzhaobo@szu.edu.cn}} (Z.~Liu),
\href{mailto:yorzenn@gmail.com}{\texttt{yorzenn@gmail.com}} (Y.~Zhuo).}
\endgroup
\begin{abstract}
In this paper, we study global controllability in arbitrary positive time for
the two- and three-dimensional incompressible Navier--Stokes equations on
smooth bounded connected domains with no-slip boundary conditions. We show that
a smooth body force supported in any prescribed interior ball can join any two
free Leray--Hopf trajectories within any time subinterval of positive length,
and that the reachable set is dense in the energy space. These results resolve
two questions of Lions. In dimension three, we further show that a localized
force acting in any single prescribed direction is sufficient for approximate
controllability in the energy space and exact null controllability, with strong
solutions for solenoidal $H^1_0$ initial data. By domain extension, the
interior results also yield controllability to smooth trajectories through any
nonempty relatively open boundary patch, as well as null controllability in a
planar rectangle controlled only at its two ends. The proofs rely on
high-frequency oscillatory controls that generate localized transport, together
with boundary-layer corrections at the wall and local exact controllability.
\end{abstract}

\section{Introduction}\label{sec:main}

Lions~\cite{Lions91,Lions97} raised the problem of global
controllability of the incompressible Navier--Stokes equations
by a force supported in an arbitrarily small interior region.
The no-slip boundary condition imposes a geometric restriction
on transport. For any fixed smooth flow satisfying this condition,
particles sufficiently close to the wall cannot reach the
control region in the prescribed time.

We prove that, in two and three dimensions, any two free
Leray--Hopf trajectories can be joined within any prescribed
time interval of positive length by a smooth force supported
in any prescribed interior ball. The key observation is that
only a compact subset of the domain needs to be transported
through the ball. We first fix the accuracy and approximate
the desired velocity increment by a compactly supported
solenoidal field. We then construct a flow under which every
point of this support visits the control ball. The main
difficulty is to realize this transport by a force in the ball
while controlling the boundary layers at the wall.
Local exact controllability removes the remaining error.

\subsection{Interior control}

Let $d\in\{2,3\}$ and let $D\subset\R^d$ be a bounded connected domain with $C^\infty$ boundary $\Sigma$. Fix $T>0$, $\nu>0$ and an open ball $B$ with $\overline B\subset D$. We consider the Navier--Stokes equations on $(0,T)\times D$,
\begin{equation}\label{eq:NS}
 u_t-\nu\Delta u+(u\cdot\nabla)u+\nabla p_u=g,\qquad \Div u=0,
\end{equation}
with $u=0$ on $(0,T)\times\Sigma$ and a body force $g$ supported in $B$.

Let $n_{\rm out}$ denote the outward unit normal on $\Sigma$, and set
\[
 \HH(D)=\{v\in L^2(D)^d:\Div v=0,\ v\cdot n_{\rm out}=0\text{ on }\Sigma\},\qquad
 \VV(D)=\HH(D)\cap H^1_0(D)^d,
\]
where the normal trace is understood in the weak sense. For a bounded open interval $I$, we set
\[
 \EE(I,D)=H^1(I;L^2(D)^d)\cap L^2(I;H^2(D)^d)
 \ \hookrightarrow\ C(\overline I;H^1(D)^d)
\]
and denote by $\EE_0(I,D)$ its subspace of solenoidal fields with zero Dirichlet trace on $\Sigma$. For homogeneous Dirichlet data we call a solution strong on $I$ if its velocity belongs to $\EE_0(I,D)$. We omit $I$ and $D$ when clear. We write $L^2_{t,x}=L^2(I\times D)^d$, $\norm{\cdot}_p$ for the spatial $L^p$ norm and $\norm v_\VV=\norm{\nabla v}_2$. We use $(\cdot,\cdot)$ for the real $L^2$ inner product and, more generally, for the integral of the pointwise scalar product whenever it is integrable. Pressures are single-valued, normalized to zero spatial mean for strong solutions and defined up to a distribution in time for weak solutions.

For a Banach space $X$, let $C_w([0,T];X)$ denote the space of weakly continuous functions from $[0,T]$ into $X$. We call a solution of \eqref{eq:NS} free if $g=0$ and $u=0$ on $(0,T)\times\Sigma$. For $g\in L^2_{t,x}$, a Leray--Hopf solution is a distributional solution $u\in C_w([0,T];\HH(D))\cap L^2(0,T;\VV(D))$ of \eqref{eq:NS} such that $\lim_{t\downarrow0}\norm{u(t)-u(0)}_2=0$ and
\[
 \tfrac12\norm{u(t)}_2^2+\nu\int_s^t\norm{u(r)}_\VV^2\,\dd r
 \le \tfrac12\norm{u(s)}_2^2+\int_s^t(g(r),u(r))\,\dd r
\]
for all $t\in[s,T]$, both at $s=0$ and for a.e.\ $s\in(0,T)$.

\begin{theorem}\label{thm:join}
For any two free Leray--Hopf solutions $u^-,u^+$ on $[0,T]$ and any $0\le a<b\le T$, there exist $a<p<q<b$, a force $g\in C_c^\infty((p,q)\times B)^d$, and a Leray--Hopf solution $u$ of \eqref{eq:NS} such that $u=u^-$ on $[0,p]$, $u\in\EE_0((p,q),D)$, and $u=u^+$ on $[q,T]$.

Moreover, for every $u_0\in\VV(D)$ and every free Leray--Hopf solution $u^+$ on $[0,T]$, there exist $g\in C_c^\infty((0,T)\times B)^d$ and a strong solution $u$ of \eqref{eq:NS} with $u(0)=u_0$ agreeing with $u^+$ on a final interval of positive length if and only if $u^+\in\EE_0((t_0,T),D)$ for some $t_0\in[0,T)$. In particular, every smooth free trajectory can be reached in the strong class.
\end{theorem}
In Lions' problem of reaching $u^+(T)$ from $u_0\in\HH(D)$ \cite[Remark~3.5]{Lions97}, we may prescribe both free trajectories and the transition window. In dimension two the initial states determine the trajectories. In dimension three we need no uniqueness assumption. Proposition~\ref{prop:joinquant} gives uniform control estimates.

As conjectured by Lions~\cite[(3.9)]{Lions97}, smooth forces supported in $(0,T)\times B$ give a dense reachable set in $\HH(D)$ from each $u_0\in\HH(D)$. Corollary~\ref{cor:density} gives density in $\VV(D)$ for $u_0\in\VV(D)$.

\subsection{A force acting in one direction}
In three dimensions a single prescribed direction suffices for global approximate and global null controllability.

\begin{theorem}\label{thm:scalar}
Let $d=3$ and fix a unit vector $e\in\R^3$. Take $g=\mathbf1_B f e$ in \eqref{eq:NS}, with $\mathbf1_B$ the indicator of $B$.
\begin{enumerate}[label=\textup{(\roman*)}]
\item For all $u_0,u_1\in\HH(D)$ and every $\eta>0$, there exist $f\in C_c^\infty((0,T)\times B)$ and a Leray--Hopf solution $u$ of \eqref{eq:NS} with $u(0)=u_0$ such that $\norm{u(T)-u_1}_2<\eta$. If $u_0\in\VV(D)$, $u$ can be chosen strong.
\item For every $u_0\in\VV(D)$, there exist $f\in L^2((0,T)\times B)$, $u\in\EE_0((0,T),D)$, and $p_u\in L^2(0,T;H^1(D))$ solving \eqref{eq:NS} with $u(0)=u_0$ and $u(T)=0$.
\end{enumerate}
\end{theorem}
The direction $e$ is prescribed before the pressure projection. Taking $e\perp a$ in part~\textup{(i)} gives density under the constraint $a\cdot g=0$ proposed by Lions~\cite[(3.10)]{Lions97}, which leaves two independent components for fixed $a\ne0$. Part~\textup{(ii)} extends the local null controllability result of Coron and Lissy~\cite{CL} to arbitrarily large initial data in $\VV(D)$. Corollary~\ref{sc:cor} also yields null controllability from finite energy in the Leray--Hopf class.

\subsection{Boundary control}

For boundary control we extend the domain across the controlled patch and place $B$ outside the original domain.

Let $O\subset\R^d$ be a bounded connected domain with $C^\infty$ boundary and let $\Gamma\subset\partial O$ be a nonempty relatively open set. We impose no slip on $\partial O\setminus\Gamma$. Denoting the trace by $\Tr$, we set
\[
 V_\Gamma=\{v\in H^1(O)^d:\Div v=0,\ \Tr v=0\text{ a.e.\ on }\partial O\setminus\Gamma\},
\]
where a.e.\ refers to surface measure. Let $H_\Gamma$ denote the closure of $V_\Gamma$ in $L^2(O)^d$. For strong solutions set
\begin{equation}\label{eq:compat}
 \mathcal I_\Gamma=\{w(0): w\in\EE((0,1),O),\ w(t)\in V_\Gamma\text{ for a.e.\ }t\in(0,1)\}.
\end{equation}
No momentum equation is imposed on $w$ in \eqref{eq:compat}.

\begin{theorem}\label{thm:bd}
Let $(\widehat u,\widehat p)$ be a smooth solution of \eqref{eq:NS} on $[0,T]\times\overline O$ with $g=0$ and $\Tr\widehat u=0$ a.e.\ on $(0,T)\times(\partial O\setminus\Gamma)$.
\begin{enumerate}[label=\textup{(\roman*)}]
\item For $u_0\in L^2(O)^d$, there exist $u\in\EE((0,T),O)$ with $u(t)\in V_\Gamma$ for a.e.\ $t\in(0,T)$ and $p_u\in L^2(0,T;H^1(O))$ solving \eqref{eq:NS} on $(0,T)\times O$ with $g=0$, $u(0)=u_0$, and $u=\widehat u$ on $[T-\delta,T]\times O$ for some $\delta\in(0,T)$ if and only if $u_0\in\mathcal I_\Gamma$. For this solution, the boundary control $\Tr u(t)$ on $\Gamma$ has zero net flux for a.e.\ $t\in(0,T)$. Moreover, if $u_0\in\VV(O)$, or if $u_0\in V_\Gamma$ and $\Gamma$ has a Lipschitz relative boundary in $\partial O$, then $u$ can be chosen in $C^\infty((0,T]\times\overline O)^d$.
\item For every $u_0\in H_\Gamma$ and every $t_1\in(0,T)$, there exists a distributional solution $u\in C_w([0,T];H_\Gamma)\cap L^2(0,T;V_\Gamma)$ of \eqref{eq:NS} with $g=0$ on $(0,T)\times O$ such that $u(0)=u_0$ with $\lim_{t\downarrow0}\norm{u(t)-u_0}_2=0$, $u\in\EE((t_1,T),O)$, and $u=\widehat u$ on $[T-\delta,T]\times O$ for some $\delta\in(0,T)$. Moreover, $u\in C([0,T];H_\Gamma)$ when $d=2$.
\end{enumerate}
\end{theorem}

By Proposition~\ref{prop:regularpatch}, the compatibility condition \eqref{eq:compat} reduces to $u_0\in V_\Gamma$ for patches with Lipschitz relative boundary, but $\mathcal I_\Gamma\subset V_\Gamma$ can be strict in dimension three. Section~\ref{sec:weakprep} explains why, for initial data in $H_\Gamma$, one may need to start with a weak solution.

With $\widehat u=0$ we obtain global null controllability. Corollary~\ref{cor:rect} covers a rectangle controlled at both ends, with no slip on the horizontal sides and arbitrary initial horizontal flux.

\subsection{Previous results}

For localized distributed controls, Imanuvilov proved local exact controllability near steady states \cite{I98} and near time-dependent solutions \cite{I01}, and Fern\'andez-Cara, Guerrero, Imanuvilov and Puel \cite{FCshort,FClong} weakened the regularity requirements on the reference trajectory. We use their Carleman estimate for the homogeneous adjoint only in the final local step to obtain smooth controls (Lemma~\ref{lem:small}).

For the Stokes system in dimension three, Lions discussed a geometric condition on the control direction in \cite[Remark~4.2]{Lions97}. For the Navier--Stokes equations, Carre\~no and Guerrero \cite{CG} proved local null controllability with $d-1$ scalar controls in any nonempty open control region. In dimension three, Coron and Lissy \cite{CL} reduced the number of controls to one, and we use their local theorem on the final interval. On the three-dimensional torus, Nersesyan \cite{Ners} proved approximate controllability of Lagrangian trajectories by a finite-dimensional force.

Existing global results for large data concern settings without a fixed uncontrolled no-slip wall. Coron and Fursikov \cite{CF} proved global exact controllability on a compact two-dimensional manifold without boundary, and Fursikov and Imanuvilov \cite[Section~1]{FI} obtained global exact controllability when the whole boundary is controlled by using an extension to a torus. Under Navier slip boundary conditions, Coron \cite{CSlip} proved global approximate controllability in dimension two, while for Navier slip conditions with friction Coron, Marbach and Sueur \cite{CMS} established global exact controllability to weak trajectories in dimensions two and three when the control region meets every boundary component. In a simply connected three-dimensional domain with Navier slip conditions, Liao, Sueur and Zhang \cite[Theorem~1.1 and Remark~1.4]{LSZ} proved global null controllability for strong solutions and discussed smooth targets.

When a fixed part of the boundary carries the no-slip condition, Coron, Marbach and Sueur \cite[Section~1.3]{CMS} formulated the global null controllability problem and Glass \cite[Open problem~3]{Glass} posed the corresponding problem of controllability to trajectories. For a fluid initially at rest controlled on one connected component of the boundary, Fern\'andez-Cara and Gonz\'alez-Burgos \cite[Theorem~1.2]{FGB} proved density of the \emph{linear span} of the terminal states, which for a nonlinear system leaves open the density of the reachable set itself. Guerrero, Imanuvilov and Puel \cite{GIP2,GIP3} established global approximate controllability in dimensions two and three while allowing body-force perturbations small in a negative Sobolev norm, and extensions to smaller controlled boundary portions in dimension three were given by Fern\'andez-Cara, De Sousa and Viera \cite{FSV}.

The effect of the wall condition is particularly clear in a rectangle. Chapouly \cite{Chap} proved global null controllability by acting at the two ends with Navier slip on the horizontal sides. With the no-slip condition on those sides, Coron, Marbach, Sueur and Zhang \cite{CMSZ} obtained global null controllability with an additional body force arbitrarily small in $L^1(0,T;H^k)$ for any prescribed integer $k\ge0$. Because the controls may depend on the tolerance, this smallness alone does not justify passing to the zero-force limit. Corollary~\ref{cor:rect} requires no body force.

\subsection{The difficulty at a no-slip wall}

Let $X$ be a smooth time-dependent velocity vanishing on $\Sigma$ and $\Phi_t$ its flow. Since $|X(t,x)|\le \norm{\nabla X(t)}_\infty\dist(x,\Sigma)$ and the distance function is $1$-Lipschitz, Gronwall's inequality gives
\[
 \dist(\Phi_t(x),\Sigma)\le
 \dist(x,\Sigma)\exp\!\left(\int_0^t\norm{\nabla X(s)}_\infty\,\dd s\right).
\]
Since $\overline B\subset D$, a collar of initial points, depending on $X$, never visits $B$ during $[0,T]$.

Our construction requires passage through $B$ only for the points in the support of a chosen compactly supported increment. A second difficulty then arises. If $Z$ is supported in $B$, its Helmholtz projection $H=PZ$ is a harmonic gradient outside $\overline B$. This allows the control to act at a distance, but $H$ may have a nonzero tangential trace. For an oscillation $\eps^{-1}H(t,t/\eps^2,x)$ the wall correction must cancel a trace of order $\eps^{-1}$. We must produce the desired transport while keeping the effect of this correction small.

\subsection{Outline of the proof}

Our three results rely on Theorem~\ref{thm:main}, which drives a perturbation $v$ of a smooth solenoidal background field $Y$ to zero by a force supported in $B$. To join free trajectories we take $Y=u^+$ on a subinterval of the window where both are smooth. For control in one direction we use $Y=0$ before approximating the terminal velocity. For boundary control we extend the target to the enlarged domain and take this extension as $Y$.

To prove Theorem~\ref{thm:main}, we first evolve $v$ without control to a smooth state $b$ and reset the clock. Given a solenoidal $c\in C_c^\infty(D)^d$ and $\delta,\tau_0>0$, we seek a strong solution of \eqref{eq:pert} with
\[
 v(0)=b,\qquad \norm{v(\tau)-b-c}_4<\delta,\qquad 0<\tau<\tau_0.
\]
Once this is done, it suffices to choose $c$ close to $-b$ in $L^4$ and apply Lemma~\ref{lem:small}. The support of $c$ may approach the wall as the accuracy increases. We fix $c$ before constructing the flow.

\emph{Transport.} In the spirit of the return method for the Euler equations \cite{CEuler,GEuler}, we first construct an auxiliary drift whose flow returns to the identity. Every point of $\supp c$ visits $B$ in the meantime. Pulling a force in $B$ back along this flow gives the required increment. We restore the boundary condition in a collar disjoint from the drift by solving the heat equation on the half-line. A single energy estimate then gives an error of order $\tau^{1/8}$ in $L^4$ (Lemma~\ref{lem:slow}). On the two-dimensional torus, Agrachev and Sarychev \cite{AS} used forcing in a few modes. Nersesyan and Rissel \cite{NR} used a return flow to localize controls for a transport equation arising from the vorticity dynamics.

\emph{Realization of the drift.} For a $2\pi$-periodic field $Z$ of mean zero supported in $B$, put $H=PZ$ and let $K$ be the mean-zero primitive of $H$ in the fast variable. Write $\avg{\cdot}$ for the period average. The effective drift has the form
\[
                M=J+\tfrac12\avg{[K,H]},
\]
where $J$ is solenoidal and supported in $B$. The bracket term has the form of the Stokes drift derived by Ilin and Morgulis \cite[(3.18), (3.22)]{IM}, who use the opposite sign convention for the bracket. Here the drift is prescribed and the oscillations are to be found. Proposition~\ref{prop:spatial} allows us to choose $J$ and $Z$ supported in $B$ so as to approximate the drift of Lemma~\ref{lem:slow} in $C_t C^1_x$ and simultaneously make
\[
       \sum_{k>0}\frac{1}{k}\norm{\Tr H_k}_{C^1_t C^8(\Sigma)}^2
\]
arbitrarily small, where $H_k$ is the $k$th Fourier coefficient. The proof uses separation and Kelvin transforms of harmonic exponentials. Products of harmonic functions appear in the linearized local Calder\'on problem \cite{DKSU}. C\^arstea and Feizmohammadi \cite{CarF} characterize matrices annihilating products of two harmonic gradients. Here we obtain vanishing of a closed distributional two-form under a boundary trace inequality (Proposition~\ref{prop:uc}).

\emph{The wall and the error equation.} To keep the force supported in $B$, we use $Z$ in the force and $PZ$ in the analysis (Section~\ref{sec:compare}). In the projected equation the large oscillation occurs in only one argument of the nonlinear term. For fixed $\nu$, the $k$th oscillatory mode has a viscous layer of thickness of order $\eps/\sqrt{|k|}$. The first normal moment of a pair of opposite modes gives the weight $1/|k|$ in the estimate of the mean wall value. A harmonic gradient balances the normal flux of the layer. Solving the heat equation twice on the half-line reduces the layer residual to $O(\eps^{1/2})$ in $L^\infty_t L^2_x$ and $O(\eps)$ in $L^\infty_t\VV'$ (Proposition~\ref{prop:comparison}), where $\VV'$ denotes the dual of $\VV$. Averaging the energy inequality over translations by at most one fast period recovers the same drift $M$ as in the velocity equation. This gives an $O(\eps)$ bound for the error in $L^\infty_t L^2_x$. The integrated dissipation then controls the $H^1$ norm and allows us to continue the strong solution in dimension three (Section~\ref{sec:rapid}). The order of parameter choices is essential: for a fixed transport time $\tau$ we make the weighted trace sum small, and with these profiles fixed we then choose $\eps$.

\emph{Control in one direction.} In three dimensions, a scalar control approximates in $L^4$ the terminal velocity produced by a smooth vector force from the same datum (Proposition~\ref{sc:endpoint}). Together with density for vector controls, this gives density in $\HH(D)$ since $L^4(D)\hookrightarrow L^2(D)$. To reach zero exactly, we first make the $L^4$ norm small. Free evolution then brings the $H^1$ norm below the threshold of the local theorem of Coron and Lissy~\cite{CL}. The main difficulty is to produce an axial torque when the domain is invariant under rotations about an axis parallel to the force. We use the interaction of the oscillating field with the harmonic gradient induced by the wall layer (Section~\ref{sc:torque}).

\emph{Boundary control.} We lift the initial difference from the target in $O$ and extend the lift to the enlarged domain. After a short time the perturbation has zero boundary values there, and Theorem~\ref{thm:main} applies. For data in $H_\Gamma$ we first construct a weak solution with no body force, allowing a nonzero trace on $\Gamma$. At arbitrarily early times its velocity belongs to $\mathcal I_\Gamma$.

Section~\ref{sec:tools} reduces Theorem~\ref{thm:main} to the transport constructed in Sections~\ref{sec:slow}--\ref{sec:rapid}. Sections~\ref{sec:joining}--\ref{sec:boundary} prove Theorems~\ref{thm:join}--\ref{thm:bd}, respectively. Appendix~\ref{sec:local} proves the strong solution estimates and Lemma~\ref{lem:small}. Appendix~\ref{sec:transfer} gives an energy argument with one wall correction.

\section{Reduction to a short-time transport problem}\label{sec:tools}
We abbreviate $H^1(I;L^2(D)^d)$, $L^2(I;H^2(D)^d)$ and $C(\overline I;H^1(D)^d)$ by $H^1_tL^2_x$, $L^2_tH^2_x$ and $C_tH^1_x$, respectively. The norm of $\EE$ is the sum of these three norms and $\EE_0$ carries the induced norm. We use $\avg{\cdot,\cdot}$ for duality or distributional pairings. For smooth compactly supported $g$, $\norm g_{C^m}$ denotes the $C^m$ norm of its zero extension to $\R\times\R^d$ ($m\ge0$).
\subsection{Control in the presence of a background flow}
To include extensions of boundary targets, we impose no boundary condition on $Y\cdot n_{\rm out}$.
\begin{theorem}\label{thm:main}
Let $B$ be an open ball with $\overline B\subset D$, and let $Y\in C^\infty([0,T]\times\overline D)^d$ be solenoidal. For each $v_0\in\VV(D)$, there exist $g\in C_c^\infty((0,T)\times B)^d$, $v\in\EE_0((0,T),D)$, and $p\in L^2(0,T;H^1(D))$ satisfying
\begin{equation}\label{eq:pert}
 \left\{
 \begin{aligned}
  &v_t-\nu\Delta v+(v\cdot\nabla)v+(Y\cdot\nabla)v
         +(v\cdot\nabla)Y+\nabla p=g &&\quad\textup{in }(0,T)\times D,\\
  &\!\Div v=0 &&\quad\textup{in }(0,T)\times D,\\
  &v=0 &&\quad\textup{on }(0,T)\times\Sigma,\\
  &v(0)=v_0 &&\quad\textup{in }D.
 \end{aligned}
 \right.
\end{equation}
Moreover, $v\in C^\infty((0,T]\times\overline D)^d$, and there exists $\delta\in(0,T)$ such that $v=0$ on $[T-\delta,T]\times D$ and $\supp g\subset(0,T-\delta)\times B$.
\end{theorem}

For \eqref{eq:pert}, the energy inequality is that of Section~1.1 with $(g,v)-((v\cdot\nabla)Y,v)$ in place of $(g,u)$, since $\Div Y=0$ and $\Tr v=0$ imply $((Y\cdot\nabla)v,v)=0$.

To reach a smooth free trajectory $\widehat u$ from $u_0\in\VV(D)$, apply Theorem~\ref{thm:main} with $Y=\widehat u$ and $v_0=u_0-\widehat u(0)$. Then $u=\widehat u+v$ agrees with $\widehat u$ on a final interval. The same argument applies when both equations contain a common smooth body force and the control $g$ acts only on $u$.

\subsection{Reduction to a short transport}
Given a smooth $b\in\VV$ and a solenoidal $c\in C_c^\infty(D)^d$, we seek to steer $b$ arbitrarily close to $b+c$ in $L^4$ in arbitrarily short time. Choosing $c$ close to $-b$ then reduces the problem to local control.
To generate this transport by oscillating forces in $B$, we use the following identities.

Let $P$ be the Helmholtz projection onto $\HH$ and $A=-P\Delta$ the positive Dirichlet Stokes operator with $D(A)=\VV\cap H^2$. We extend $(\cdot,\cdot)$ bilinearly to complex fields. Set
\[
 (Dz)_{ij}=\partial_j z_i,\quad (\Div Q)_i=\partial_j Q_{ij},\quad
 \RR(z,X)=(Dz-Dz^\top)X,\quad A_X z=P\RR(z,X).
\]
In $\VV'$ define $\avg{Aw,\phi}=(Dw,D\phi)$ and $\avg{P\Div Q,\phi}=-(Q,D\phi)$ for $w,\phi\in\VV$ and $Q\in L^2(D)^{d\times d}$.
Summing repeated spatial indices gives
$\RR(z,X)=(X\cdot\nabla)z+(DX)^\top z-\nabla(X\cdot z)$.
Thus $A_X$ acts by the Lie derivative of a one-form modulo gradients. In particular $\RR(z,z)=(z\cdot\nabla)z-\nabla(|z|^2/2)$, so \eqref{eq:pert} projects to
\begin{equation}\label{eq:rot}
 P\big((\Dt)v+\RR(v+Y,v+Y)-\RR(Y,Y)-g\big)=0 .
\end{equation}
For smooth $X,Z,z$,
\begin{equation}\label{eq:bracket}
 [A_X,A_Z]z=A_{[X,Z]}z,\qquad [X,Z]=(X\cdot\nabla)Z-(Z\cdot\nabla)X.
\end{equation}
Indeed Lie derivatives preserve gradients, so their commutator identity descends through $P$ regardless of the trace of $z$. For solenoidal $X$ and $w\in\VV$, integration by parts gives
\begin{equation}\label{eq:sym}
 (A_Xw,w)=((w\cdot\nabla)X,w)=-(w\cdot\nabla w,X)
\end{equation}
even if $X$ has nonzero normal trace. For tangent $X$, \eqref{eq:sym} also holds for smooth $w\in\HH$.

We complete the control from small $L^4$ data using the following lemma (proved in Appendix~\ref{sec:final}).

\begin{lemma}\label{lem:small}
Fix $0\le a<T$, an open ball $B$ with $\overline B\subset D$ and a family of smooth solenoidal fields on $[0,T]\times\overline D$ with uniform bounds on all derivatives. There exist $r,C,C_m>0$ and a compact set $K\subset(a,T)\times B$ such that for every $Y$ in this family and $v_0\in\VV(D)$ with $\norm{v_0}_\VV<r$, one can choose $g\in C_c^\infty((a,T)\times B)^d$ supported in $K$ so that the strong solution $v\in\EE_0((a,T),D)$ of \eqref{eq:pert} with $v(a)=v_0$ vanishes near $T$ and satisfies
\[
 \norm v_{\EE_0}\le C\norm{v(a)}_\VV,\qquad
 \norm g_{C^m}\le C_m\norm{v(a)}_\VV\quad\textup{for all integers }m\ge0.
\]
Here $r,K,C$ depend only on $D,\nu,B,a,T$ and the derivative bounds of the family, while $C_m$ also depends on $m$.

Moreover, for every $\eta>0$ there exists $\delta>0$ such that for every $Y$ in this family, $t_0\in[0,T/3]$ and $v_0\in\VV(D)$ with $\norm{v_0}_4<\delta$, the free strong solution of \eqref{eq:pert} with $v(t_0)=v_0$ exists on $[t_0,T/2]$ and satisfies $\norm{v(T/2)}_\VV<\eta$.
\end{lemma}

\subsection{Proof of Theorem~\ref{thm:main} and density of the reachable set}\label{sec:assembly}

\begin{proof}[Proof of Theorem~\ref{thm:main}]
By Lemma~\ref{lem:small}, choose $\delta>0$ so that any datum in $\VV$ of $L^4$ norm below $\delta$ at any $t_0\in[0,T/3]$ evolves freely to a state at $T/2$ small enough in $\VV$ for local control on $[T/2,T]$.
Evolve freely from $v_0$ to a smooth state $b$ at $0<t_b<T/6$. Reset time at $t_b$, writing $Y$ for $Y(t_b+\cdot)$ during the transport.

For $p=2,4$ the $L^{p'}$ annihilator of the solenoidal fields in $C_c^\infty(D)^d$ consists of
$W^{1,p'}$ gradients by de Rham's lemma and Poincar\'e's inequality.
The $L^p$ closure of the test fields thus contains every smooth
solenoidal tangent field and for $p=2$ equals $\HH$.
Applying this density result to $-b$ with $p=4$, choose a solenoidal $c\in C_c^\infty(D)^d$ with $\norm{b+c}_4<\delta/2$. It suffices to achieve $\norm{v(\tau)-b-c}_4<\delta/2$ for some $0<\tau<T/6$.

For this $c$, Lemma~\ref{lem:slow} gives $a^0(\tau)\to b+c$ in $L^4$ as $\tau\downarrow0$. With $\tau$ fixed, approximate
the drift by Proposition~\ref{prop:spatial}. Proposition~\ref{prop:comparison}
gives $a(\tau)\to a^0(\tau)$ in $H^1$ as $\rho\downarrow0$. Both slow
paths agree with the free evolution near zero. Finally,
Proposition~\ref{prop:strong} gives $v(\tau)\to a(\tau)$ in $L^4$
as $\eps\downarrow0$ for fixed profiles. Hence
\begin{equation}\label{eq:increment}
 \lim_{\tau\downarrow0}\limsup_{\rho\downarrow0}\limsup_{\eps\downarrow0}
 \norm{v(\tau)-b-c}_4=0 .
\end{equation}
For fixed $\eps$ the force preceding \eqref{eq:shifted} depends
affinely on the velocity with smooth coefficients. By Appendix~\ref{sec:local}
it is smooth with compact support in $(0,\tau)\times B$.

By \eqref{eq:increment}, we can choose first $\tau<T/6$, then $\rho$ and finally $\eps$ so that
\[
 \norm{v(\tau)}_4\le\norm{v(\tau)-b-c}_4+\norm{b+c}_4<\delta .
\]
In the original time variable $t_b+\tau<T/3$. Evolve freely to $T/2$
and use the first assertion of Lemma~\ref{lem:small} on $[T/2,T]$.
The paths match in $\VV$, and the controls vanish near the joins.
Thus the combined force is smooth with compact support in $(0,T)\times B$.
Appendix~\ref{sec:local} gives positive-time smoothness and $I-P$
recovers $\nabla p\in L^2$ by \eqref{eq:prod}.
\end{proof}

\begin{corollary}\label{cor:density}
For \eqref{eq:pert} with any $Y$ as in Theorem~\ref{thm:main}, any positive horizon and any initial datum in $\VV$, the terminal states attained by strong solutions are dense in $\VV$ in the $H^1$ metric. For initial data in $\HH$, the terminal states attained by weak solutions satisfying the energy inequality are dense in $\HH$ in the $L^2$ norm.
\end{corollary}
\begin{proof}
By Theorem~\ref{thm:main}, drive $v$ to zero by $T/2$ and keep it there until $T-h/2$, where $0<h<T/2$. Given $b_*\in\VV$, let $z$ solve \eqref{eq:pert} freely from $z(T-h)=b_*$. The contraction based on \eqref{eq:prod} bounds $z$ in $\EE_0$ uniformly for small $h$. Since $z$ is smooth on $[T-h/2,T]$, apply Theorem~\ref{thm:main} there to $v-z$ with background $Y+z$ and initial value $-z(T-h/2)$. Thus $v$ agrees with $z$ near $T$, and the Stokes estimate and \eqref{eq:prod} give
\[
 v(T)=z(T)=e^{-\nu hA}b_*+O_\VV(h^{1/8})\longrightarrow b_*
 \quad\text{in }\VV .
\]
For data in $\HH$, follow the free evolution of Section~\ref{sec:weakprep} to an arbitrarily early time when $v\in\VV$ and the energy inequality can be restarted. The additional term $-((v\cdot\nabla)Y,v)$ is bounded in absolute value by $\norm{DY}_\infty\norm v_2^2$. Apply the strong result from this same state. Adding the energy equality on the remaining interval to the preceding inequality gives the energy inequality across the join. Density of $\VV$ in $\HH$ concludes the proof.
\end{proof}

\section{Short transport with a correction at the wall}\label{sec:slow}
Fix an open ball $B$ with $\overline B\subset D$. Translate the initial time to zero for each short construction. For a smooth tangent solenoidal drift $M$ and a local source $f$ consider the auxiliary equation
\begin{equation}\label{eq:slow}
 P\big((\Dt)a+\RR(a+Y,a+Y+M)-\RR(Y,Y)-f\big)=0,\qquad \Div a=0 .
\end{equation}
Here $a|_\Sigma=0$. Replacing the auxiliary drift by a local force will require a small adjustment of this trace.

\begin{lemma}\label{lem:slow}
For each solenoidal $c\in C_c^\infty(D)^d$, one can choose $f\in C_c^\infty((0,\tau)\times B)^d$ and
\begin{equation}\label{eq:M0}
 M_0(t,x)=\sum_j\lambda_j(t)\Div Q_j(x),\qquad
 \lambda_j\in C_c^\infty(0,\tau),\quad Q_j^\top=-Q_j,\quad Q_j\in C_c^\infty(D)^{d\times d},
\end{equation}
both depending on $\tau$ but independent of $b$, so that for each $b\in\VV\cap C^\infty(\overline D)^d$ and all sufficiently small $\tau>0$, \eqref{eq:slow} with $M=M_0$ has a strong solution $a^0$ with $a^0(0)=b$ and
\[
 \sup_{0\le t\le\tau}\norm{a^0(t)}_4=O(1),\qquad \norm{a^0(\tau)-b-c}_4\to0\quad(\tau\downarrow0).
\]
\end{lemma}

\begin{proof}
We first construct the transport in the absence of viscosity.
Choose $X$ of form \eqref{eq:M0} on $(0,1)$ whose flow $\Phi_\sigma$ returns to the identity and carries every point of $\supp c$ through $B$. Move a point to $B$ and retrace its path. Extend its velocity $q$ by taking the divergence of $(q\otimes x-x\otimes q)/(d-1)$ cut off smoothly in $D$ and unchanged near the path. This works on a neighborhood. Concatenate finitely many such smooth loops, stationary near their ends.

Write $\Phi^*z=(D\Phi)^\top(z\circ\Phi)$. By compactness choose a nonnegative test function on $\{(s,x):0<s<1,\ \Phi_s(x)\in B\}$ with positive time integral near $\supp c$. Normalize to unit time integral there, multiply by $c$ and extend by zero to obtain $\Phi_s^*F$ for $F\in C_c^\infty((0,1)\times B)^d$. Prescribe modulo gradients
\[
 \Phi_\sigma^*v\equiv b+Y(0)+\int_0^\sigma\Phi_s^*F\,\dd s,\qquad v-Y(0)\in\HH .
\]
Invert the pullback and project $v-Y(0)$ by $P$. Since $\partial_\sigma(\Phi_\sigma^*v)=\Phi_\sigma^*(\partial_\sigma v+(X\cdot\nabla)v+(DX)^\top v)$ and pullback preserves gradients, $\partial_\sigma v+A_Xv=PF$. Since $\Phi_1=\mathrm{Id}$, $v(1)=v(0)+c=b+Y(0)+c$.

We now restore the no-slip condition.
Put $\ell=\sqrt\tau$, $\sigma=t/\tau$, $M_0=X(\sigma)/\tau$ and
$f=F(\sigma)/\tau$. In a fixed collar disjoint from $\overline B$
and $\supp X$ write $r=\dist(x,\Sigma)$, $N=\nabla r$ and $y$ for
the nearest point on $\Sigma$. Choose a cutoff $\chi(r)$ supported
there and equal to one near zero. The trace
$h=-\Tr(v-Y(0))$ is tangential and vanishes near $\sigma=0$.
Let $V_\sigma=\nu V_{qq}$ on $q>0$ with zero initial value and
$V|_{q=0}=h$. Set
\[
 \TT\psi=\Div(\psi\otimes N-N\otimes\psi),\qquad
 L=\ell\TT\!\left(\chi(r)\int_0^{r/\ell}V(\sigma,y,q)\,\dd q\right).
\]
Then $\Div L=0$ and $\Tr L=h$ since the primitive vanishes at zero.
The half-line heat formula
\[
 V(\sigma,y,q)=\int_0^\sigma
 \operatorname{erfc}\!\left(\frac{q}{\sqrt{4\nu(\sigma-s)}}\right)
 \partial_s h(s,y)\,\dd s
\]
gives Gaussian decay in $q$ also for derivatives, since we can move
time derivatives onto $h$ and use $V_{qq}=V_\sigma/\nu$. Differentiating
the upper limit in the formula for $L$ gives $L=\chi V(\sigma,y,r/\ell)+O(\ell)$, with the remainder
still $O(\ell)$ after $\partial_\sigma$ or up to two scaled derivatives
$\ell\nabla$. Hence $|\nabla r|=1$ gives
\[
 \norm L_4\le C\ell^{1/4},\qquad
 \norm{(\partial_\sigma-\nu\ell^2\Delta)L}_\infty\le C\ell .
\]

Set $a=v-Y(0)+L$, with zero trace and initial value $b$. Since $A_XL=0$, the residual multiplied by $\tau$ in \eqref{eq:slow} consists of $P(\partial_\sigma-\nu\ell^2\Delta)L=O_{L^2}(\ell)$, $A_X(Y(t)-Y(0))=O_{L^2}(\ell^2)$ for $t=\ell^2\sigma$, and $\ell^2P(\RR(a+Y,a+Y)-\RR(Y,Y)-\nu\Delta(v-Y(0)))=O_{L^2}(\ell)$ since $\norm a_\infty+\ell\norm{\nabla a}_\infty\le C$. Thus $w=a^0(t)-a$ satisfies
\[
 w_\sigma+\nu\ell^2Aw+A_X w+
 \ell^2 P\big(((a+Y+w)\cdot\nabla)w+(w\cdot\nabla)(a+Y)\big)
 =O_{L^2}(\ell).
\]
Test with $Aw+\ell^{-2}w$ and put $x=\norm w_2$, $z=\norm w_\VV$.
By \eqref{eq:sym} the drift contributes at most
$C(z^2+\ell^{-2}x^2+x\norm{Aw}_2)$, since
\[
 A_Xw=[X,w]+P((DX+DX^\top)w),\qquad
 |([X,w],Aw)|=|(\nabla[X,w],\nabla w)|\le C z^2 .
\]
Indeed $[X,w]\in\VV$ by compact support and solenoidality, and the
leading term integrates to zero since $\Div X=0$.
Inside $P$ the linear terms have $L^2$ norm at most $C(z+\ell^{-1}x)$. Against $w$ only $(w\cdot\nabla)(a+Y)$ contributes, at most $C\ell^{-1}x^2\le C\ell^{-2}x^2$ since $\Div(a+Y)=0$ and $\Tr w=0$. By the Stokes estimate $|((w\cdot\nabla)w,Aw)|\le C\norm w_3\norm{Aw}_2^2$. While $C\norm w_3\le\nu/4$, we absorb this term and apply Young's inequality to obtain
\[
 \partial_\sigma(z^2+\ell^{-2}x^2)+\nu\ell^2\norm{Aw}_2^2
 \le C(1+z^2+\ell^{-2}x^2).
\]
From $w(0)=0$, Gronwall gives $z+\ell^{-1}x\le C$, so $\norm w_3^2\le Cxz\le C\ell$ closes the estimate up to $\sigma=1$. Uniformly, $\norm w_4+\norm L_4\le C(x^{1/4}z^{3/4}+\ell^{1/4})\le C\tau^{1/8}$, as required.
\end{proof}

\section{Producing transport with small wall traces}\label{sec:brackets}
Use fast time $s$ of period $2\pi$, average $\avg{\cdot}$ and Fourier convention $H=\sum_k H_k e^{\mathrm iks}$. We split the proof of the drift approximation into a Hahn--Banach reduction and a unique continuation result for closed distributional two-forms.

\subsection{Spatial approximation and choice of frequencies}
\begin{proposition}\label{prop:spatial}
Given $M_0$ in \eqref{eq:M0} and $\rho>0$ there exist a solenoidal $J\in C_c^\infty((0,\tau)\times B)^d$ and a real trigonometric polynomial $Z(t,s,x)$ with coefficients in $C_c^\infty((0,\tau)\times B)^d$ and frequencies $k=\pm 4^j$, $j\ge0$, with the following properties. Set $H=PZ$, $K_s=H$, $\avg K=0$ and
\begin{equation}\label{eq:drift}
 M=J+\tfrac12\avg{[K,H]},\qquad h=\Tr H,\qquad
 \beta_k=\norm{h_k}_{C^1_t C^8(\Sigma)}.
\end{equation}
Then $M$ is solenoidal, tangent to $\Sigma$, and
\begin{equation}\label{eq:cost}
 \norm{M-M_0}_{C^0_t C^1_x}<\rho,\qquad
 \sum_{k>0}\frac{\beta_k^2}{k}<\rho^2 .
\end{equation}
\end{proposition}

\begin{proof}
Brackets preserve solenoidality and tangency. In $C_t^0 C_x^1\times\R$
the pairs $(M,r)$ given by \eqref{eq:drift} with $r\ge\sum_{k>0}\beta_k^2/k$
form a convex cone. Indeed, scaling $J,Z$ by $a,\sqrt a$ multiplies
both drift and cost by $a$ for $a\ge0$. To add two pairs take
\[
 J=J_1+J_2,\qquad Z(t,s,x)=Z_1(t,s,x)+2^m Z_2(t,4^m s,x).
\]
The second field and its primitive acquire factors $2^m$ and $2^{-m}$,
leaving the drift and cost unchanged. For large integers $m$ the
spectra are disjoint, so the mixed averages vanish and the costs add.

If $(M_0,0)$ were outside the closure, Hahn--Banach would give
a functional $(u,r)\mapsto\Lambda(u)-\alpha r$ nonpositive on the cone with
$\Lambda(M_0)>0$ and $\alpha\ge0$. By \eqref{eq:M0},
$\Lambda(\lambda_j\Div Q_j)>0$ for some $j$. By polarization against a smooth cutoff in $C_c^\infty(0,\tau)$ equal to one on $\supp\lambda_j$,
$\lambda_j$ is a difference of squares in $C_c^\infty(0,\tau)$. Thus for some
real $\psi\in C_c^\infty(0,\tau)$ the functional
$\ell(u)=\Lambda(\psi^2u)$ satisfies $\ell(\Div Q_j)\ne0$.
Restricting test fields to $\overline D$ identifies $\ell$ with a distributional one-form on $\R^d$.

Taking $Z=0$ shows that $\ell$ annihilates solenoidal tests in $B$.
For $U\in C_c^\infty(B;\mathbb C^d)$ set $X=PU$ and take $J=0$,
$Z=\sqrt2\,\psi\Re(e^{-\mathrm i s}U)$. Then
\[
 M=\psi^2[\Re X,\Im X],\qquad
 \beta_1^2=\tfrac12\norm{\psi}_{C^1}^2\norm{\Tr X}_{C^8(\Sigma)}^2 .
\]
Testing also with $\overline U$ gives $|\ell([\Re X,\Im X])|\le \alpha\beta_1^2$.
By homogeneity we may assume $\alpha\norm\psi_{C^1}^2\le1$.

For skew tests $Q$, $\ell(\Div Q)=\avg{\mathcal C_{ij},Q_{ij}}$ with $\mathcal C=\tfrac12\dd\ell$, so it suffices to show $\mathcal C=0$ in $D$. It is closed, of order at most two, supported in $\overline D$ and zero in $B$. Since $\Div\Im(X\otimes\overline X)=[\Re X,\Im X]$, we obtain
\begin{equation}\label{eq:pairing}
 |\avg{\mathcal C_{ij},X_i\overline{X_j}}|
 \le\tfrac12\norm{\Tr X}_{C^8(\Sigma)}^2 .
\end{equation}
Proposition~\ref{prop:uc} gives $\mathcal C=0$ in $D$, contradicting
$\ell(\Div Q_j)\ne0$. This proves \eqref{eq:cost}.
\end{proof}

The tensor hypothesis matters. In the annulus $1<|x|<2$ the closed form $e_\theta/|x|$ annihilates $J$ by exactness on $B$ and all brackets by the divergence identity and tangency. Yet it pairs positively with $\gamma(|x|)e_\theta$ for nonzero nonnegative $\gamma\in C_c^\infty(1,2)$.

\subsection{Unique continuation for closed distributional two-forms}
\begin{proposition}\label{prop:uc}
Let $\mathcal C=(\mathcal C_{ij})$ be a real skew-symmetric distribution of order at most two on $\R^d$, supported in $\overline D$, satisfying $\dd\mathcal C=0$ on $\R^d$ and $\mathcal C|_B=0$. If \eqref{eq:pairing} holds for every $X\in P C_c^\infty(B;\mathbb C^d)$, then $\mathcal C=0$ in $D$.
\end{proposition}
\begin{proof}
Suppose for contradiction that $\supp\mathcal C\cap D\ne\varnothing$, and let $W$ be the component of $D\setminus\supp\mathcal C$ containing $B$.

We first extend the class of test fields.
The $C^8(\overline D)$ closure of
$P C_c^\infty(B;\mathbb C^d)+C_c^\infty(W;\mathbb C^d)$ still satisfies
\eqref{eq:pairing}. The second summand changes neither the trace nor
the field near $\supp\mathcal C$, and smooth extension gives continuity
of the pairing.

Fix $\gamma\in C_c^\infty(B)$ of integral one. For $\varphi\in C_c^\infty(W;\mathbb C)$
solve
\[
 \Delta b_\varphi=\varphi-\gamma\int_D\varphi,\qquad
 \partial_{n_{\rm out}} b_\varphi=0 .
\]
We claim that $\nabla b_\varphi$ belongs to this closure. If a continuous linear functional $\ell$
annihilates the sum, then $F(\varphi)=\ell(\nabla b_\varphi)$ defines a
distribution in $W$ by Neumann regularity. It is harmonic in $W$ since
$\nabla b_{\Delta\varphi}=\nabla\varphi$. For every $U\in C_c^\infty(B;\mathbb C^d)$,
the identity $\nabla b_{\Div U}=U-PU$ yields
$-\avg{\nabla F,U}=\avg{F,\Div U}=\ell(U-PU)=0$, so $F$ is constant on $B$.
Since $\nabla b_\gamma=0$, this constant is zero. Harmonic
continuation on $W$ and Hahn--Banach prove the claim.

By connectedness, we may choose the center of inversion as the origin in $W$ near $\partial W\cap D$ and rescale so that $\dist(0,\supp\mathcal C)=1$ and $\dist(0,\Sigma)>4$. Inversion separates the exponential growth rates by mapping $\Sigma$ into $|y|<1/4$ while the transformed support meets $|y|=1$. For real $v\perp\eta$ of equal length set
\[
 y=\kappa(x)=x/|x|^2,\qquad
 f_0=|x|^{2-d}e^{(v+\mathrm i\eta)\cdot y/2}.
\]
This Kelvin transform is harmonic off zero since $v+\mathrm i\eta$ is null.
Cut $f_0$ off near zero to obtain a smooth $f$ equal to $f_0$ outside
$B_{1/2}(0)$. Then $\Delta f\in C_c^\infty(W)$. Taking $b=b_{\Delta f}$
gives
\[
 \Delta(b-f)=-\gamma\int_\Sigma\partial_{n_{\rm out}}f,\qquad
 \partial_{n_{\rm out}}(b-f)=-\partial_{n_{\rm out}}f .
\]
On $\Sigma$ we have $|y|<1/4$. Hence $\Tr\nabla b$ and $\nabla(b-f)$
are bounded in every fixed smooth norm by $e^{|v|/8}$ up to polynomial
factors, by Neumann estimates. Near $\supp\mathcal C$ we have $|y|<5/4$,
so the corresponding bound for $\nabla f$ is $e^{5|v|/8}$ up to such
factors. Apply \eqref{eq:pairing}, up to a fixed constant factor from rescaling, to $\nabla b$ and expand using
$\nabla b=\nabla f+\nabla(b-f)$. The cross terms are bounded by
$e^{3|v|/4}$ up to polynomial factors, uniformly in $\eta$.

To identify the resulting pairing, set $a_i=\partial_j\mathcal C_{ji}$
and view $a$ as a one-form. Closedness gives
$(\dd a)_{ij}=\partial_i a_j-\partial_j a_i=\Delta\mathcal C_{ij}$.
The pullbacks under the involution $\kappa$ have compact support
away from zero and extend by zero. The change of variables formula
$|\det D\kappa|(D\kappa)^{-1}=|x|^{4-2d}(D\kappa)^\top$ gives
\[
 \mathrm i\avg{\kappa^*a,\eta e^{v\cdot y}}
 =\avg{a,\overline f\nabla f-f\nabla\overline f}
 =2\avg{\mathcal C_{ij},\partial_i f\,\partial_j\overline f}.
\]
The Hessians cancel by skew symmetry. Linearity in $\eta$ extends the bound to $\eta\perp v$, $|\eta|\le|v|$. For $\eta=v_j e_i-v_i e_j$ ($i<j$), integration by parts gives $\avg{(\dd(\kappa^*a))_{ij},e^{v\cdot y}}=\avg{\kappa^*a,\eta e^{v\cdot y}}$. Thus $\dd(\kappa^*a)=\kappa^*(\Delta\mathcal C)$ yields, for some constants $C,m>0$,
\begin{equation}\label{eq:kelvin}
 \big|\avg{(\kappa^*\Delta\mathcal C)_{ij},e^{v\cdot y}}\big|
 \le C(1+|v|)^m e^{3|v|/4}.
\end{equation}
Applying Lemma~\ref{lem:support} to \eqref{eq:kelvin} puts the transformed support in $|y|\le3/4$.
Thus $\Delta\mathcal C=0$ on $|x|<4/3$. Since $\mathcal C=0$ on
$|x|<1$, harmonic continuation contradicts $\dist(0,\supp\mathcal C)=1$.
\end{proof}

\begin{lemma}\label{lem:support}
If a compactly supported distribution $S$ satisfies
$|\avg{S,e^{v\cdot y}}|\le C(1+|v|)^m e^{h_*|v|}$ for real $v$, then $\supp S\subset\{|y|\le h_*\}$.
\end{lemma}
\begin{proof}
For any unit $\theta$ and real $\zeta$, initially for $\Re z$ large,
\[
 \left\langle S,\frac{e^{\zeta\cdot y}}{z-\theta\cdot y}\right\rangle
 =\int_0^\infty e^{-s z}\avg{S,e^{(s\theta+\zeta)\cdot y}}\,\dd s.
\]
The right side is holomorphic for $\Re z>h_*$. Thus the lower and upper boundary values on $(h_*,\infty)$ agree. Testing their difference against $\varphi\in C_c^\infty(h_*,\infty)$ gives $2\pi\mathrm i\avg{S,e^{\zeta\cdot y}\varphi(\theta\cdot y)}=0$ by Poisson approximation with all derivatives. Analytic continuation from $\zeta$ to $\mathrm i\zeta$ and Fourier uniqueness give $\varphi(\theta\cdot y)S=0$. Vary $\theta,\varphi$.
\end{proof}

\section{Approximation of the flow and correction at the wall}\label{sec:compare}
Fix $\tau$, $M_0$, $f$, $b$ and the strong path $a^0$ from Lemma~\ref{lem:slow}. Choose $J,Z,H,K,M$ by Proposition~\ref{prop:spatial}. We write $[\,\cdot\,]_\eps$ for evaluation at $s=t/\eps^2$ in profiles and operators, also setting $\xi=r/\eps$ in wall profiles. Put
\[
 \ell_\eps=J+\eps^{-1}[Z]_\eps,\qquad
 g=f+(\Dt)\ell_\eps+\RR(\ell_\eps,v+Y).
\]
For each fixed $\eps>0$ this is a local forcing law supported in $B$, with an affine zeroth-order dependence on $v$. The equation \eqref{eq:rot} becomes $P\NN_\eps(v)=0$ for
\begin{equation}\label{eq:shifted}
 \NN_\eps(v)=(\Dt)(v-\ell_\eps)
 +\RR(v-\ell_\eps+Y,v+Y)-\RR(Y,Y)-f.
\end{equation}
Since $\ell_\eps-P\ell_\eps$ is a gradient, replacing $\ell_\eps$ by $P\ell_\eps=J+\eps^{-1}[H]_\eps$ leaves $P\NN_\eps$ unchanged. The force itself uses $\ell_\eps$, so it stays local. For each solution we take the resulting $g(t,x)$ as a prescribed force.

\begin{proposition}\label{prop:comparison}
Assume $b$ lies on a smooth solution of \eqref{eq:pert} with $g=0$ across the initial time, as arranged in Section~\ref{sec:assembly}. For all sufficiently small $\rho$ in \eqref{eq:cost} there is a strong solution $a$ of \eqref{eq:slow} for $M$, with $a(0)=b$, a smooth tangential wall value supported in time in $(0,\tau)$, and $\norm{a-a^0}_{\EE}\to0$ as $\rho\downarrow0$.
For these fixed profiles and all sufficiently small $\eps>0$ there is $\zeta_\eps\in\EE_0$ equal to $a$ near both time endpoints with
\begin{equation}\label{eq:resbound}
 \norm{P\NN_\eps(\zeta_\eps)}_{L^\infty_t\HH}\le C_*\eps^{1/2},\qquad
 \norm{P\NN_\eps(\zeta_\eps)}_{L^\infty_t\VV'}\le C_*\eps .
\end{equation}
Here $r(x)=\dist(x,\Sigma)$, and the dual norm uses $\norm{\nabla\cdot}_2$ on $\VV$. There is a smooth solenoidal $G(t,s,x)$, periodic in $s$, such that $\avg G=J$ and $G-J$ is a harmonic gradient. With this choice we have
\begin{align}
 d_\eps&=\zeta_\eps+Y-\eps^{-1}[H]_\eps-[G]_\eps,\label{eq:ddef}\\
 \norm{d_\eps}_\infty+\norm{r\nabla d_\eps}_\infty&\le C_*\eps^{-1},\qquad
 \norm{\nabla d_\eps}_\infty\le C_*\eps^{-2},\label{eq:large}\\
 \norm{r(d_\eps-a-Y)}_\infty&\le C\rho+C_*\eps .\label{eq:hardycoef}
\end{align}
Here $C$ is independent of the oscillators. Throughout the sequel, positive constants $C_*,c_*$ and the symbols $O_*(\cdot),o_*(\cdot)$ as $\eps\downarrow0$ may depend on all the fixed profiles but are independent of $\eps$.
\end{proposition}

\subsection{The interior cancellation}\label{sec:bulk}
Use the collar, cutoff and operator $\TT$ of Section~\ref{sec:slow}.
For tangential $g$ set
\begin{equation}\label{eq:cutlift}
 E_l g=\TT\big(r\chi(r/l)g(y)\big),\qquad 0<l\le1 .
\end{equation}
Skew symmetry and $\partial_N r=1$ give $PE_l g=E_l g$ and $\Tr E_l g=g$.

The Fourier expansions in $s$ are finite. All layers decay exponentially with their derivatives. The solution of $V_s=\nu V_{\xi\xi}$ with wall value $-h$ is
\begin{equation}\label{eq:V}
 V=-\sum_{k\ne0}h_k e^{\mathrm iks-\alpha_k\xi},\qquad
 \alpha_k=\sqrt{\mathrm ik/\nu},\quad\Re\alpha_k>0 .
\end{equation}
By \eqref{eq:cost} and Cauchy--Schwarz, splitting at $2^j\xi=1$,
\begin{equation}\label{eq:lacunary}
 \xi^2|V|^2\le4\sum_{k>0}\frac{\beta_k^2}k\,
 \sum_{j\ge0}(2^j\xi)^2 e^{-\sqrt{2/\nu}\,2^j\xi}\le C\rho^2 .
\end{equation}

To compensate for the normal flux, we introduce a harmonic gradient.
Let $\Div_\Sigma$ and $\nabla^\Sigma$ denote the surface divergence and
covariant differentiation on $\Sigma$. For a decaying tangential profile
$F$, let $\mathcal G F$ be the gradient of a harmonic function on $D$
with inward normal derivative $-\Div_\Sigma\int_0^\infty F\,\dd q$.
This datum has zero integral. Put $G=J+\mathcal G V$, so $\avg G=J$.

Since $K_s=H$, averaging $\partial_s(A_K^2)$ gives
$\avg{A_H A_K}=-\avg{A_K A_H}$. By \eqref{eq:bracket} and \eqref{eq:drift},
\begin{equation}\label{eq:meantransport}
 \avg{A_H A_K}=-\tfrac12 A_{\avg{[K,H]}}=A_{J-M}.
\end{equation}
Thus $A_{G-M}-A_H A_K$ has mean zero. We use the periodic primitive $\partial_s^{-1}$ of mean zero to cancel interior oscillations of orders $\eps^{-1}$ and $1$. The tangential trace is removed by $E_\eps$.
Write $W(0)=W|_{\xi=0}$ and likewise for $V,\delta W$.
For smooth solenoidal tangent $a$ and tangential $W$ with $W(0)=-\Tr a$, set $F=V+\eps W$ and
\begin{equation}\label{eq:zeta0}
 \begin{aligned}
 z&=H+\eps(a+J+\mathcal G F)
       -\eps^2\big(A_K+\eps\partial_s^{-1}(A_{G-M}-A_H A_K)\big)(a+Y),\\
 L&=\eps\TT\!\left(\chi(r)\int_\infty^{r/\eps}F\,\dd q\right)
       -E_\eps\Tr\!\left(z+\eps\TT\!\left(\chi(r)\int_\infty^{r/\eps}F\,\dd q\right)\right),\\
 \zeta_\eps&=\eps^{-1}[z+L]_\eps .
 \end{aligned}
\end{equation}
At the wall, $N\cdot\TT b=-\Div_\Sigma b$ for fields tangent to the
parallel surfaces, so the normal traces of $z$ and the integral term
in $L$ cancel exactly. Hence the trace argument of $E_\eps$ is
tangential, both $z$ and $L$ are solenoidal, and \eqref{eq:cutlift}
enforces no slip for $\zeta_\eps$.

Subtract the projected slow residual at $a$ from $P\NN_\eps(\eps^{-1}[z]_\eps)$,
using $\partial_t[z]_\eps=[\partial_t z+\eps^{-2}\partial_s z]_\eps$. The gradients $H-Z$ and $\mathcal G F$
drop out of the projected heat term and the first slot of $\RR$.
In the second slot $J+\mathcal G F=G+O_*(\eps)$. Thus the increment
in the rotation term is
\[
 \big(\eps^{-1}A_H+A_{G-M}-A_H A_K\big)(a+Y)+O_*(\eps),
\]
where the product comes from $P\RR(-\eps A_K(a+Y),\eps^{-1}H)$.
The fast derivative of the last term in $z/\eps$ cancels all three
terms, leaving $O_*(\eps)$ in every fixed spatial norm.

\subsection{Two successive corrections using the heat equation on the half-line}\label{sec:wallcalc}
For $x=y+\eps\xi N(y)$ and independent $t,s$, write
$(\Dt)_{\rm phys}=\partial_t+\eps^{-2}\partial_s-\nu\Delta_x$ with $\xi=r/\eps$.
Only finitely many frequencies occur in $s$. The layer estimates also hold for derivatives of any fixed order
in $(t,s,y,\xi)$, possibly with a smaller exponential decay rate.

\emph{The leading residual.}
In the collar $\ell_\eps=0$. Adding $L/\eps$ to $z/\eps$ changes
\eqref{eq:shifted} by $\eps^{-2}R$ modulo gradients, where
\[
 R=\eps(\Dt)_{\rm phys}L+(DL)(z+L+\eps Y)+D(z+\eps Y)L .
\]
The cutoffs let us extend $R$ by zero past the collar.
Use the tangential representative
$R_\eps(a,W)=R-\eps\nabla\int_\infty^{r/\eps}R(t,s,y,q)\cdot N(y)\,\dd q$.
This subtracts the normal component and changes the tangential part
only by $O_*(\eps e^{-c_*\xi})$. We claim
\begin{equation}\label{eq:triangular}
 R_\eps(a,W)=R_0(0,0)+(\partial_s-\nu\partial_{\xi\xi})W
                   +O_*(\eps e^{-c_*\xi}).
\end{equation}
Here $R_0$ denotes the limit at fixed $t,s,y,\xi$.

Indeed, the upper limit in \eqref{eq:zeta0} gives $\chi(r)F$.
Since $h+V(0)=\Tr a+W(0)=\Tr J=0$, the coefficient of $\eps$ in the trace
lifted by $E_\eps$ is $\Tr(\mathcal G V+\TT(\int_\infty^0 V\,\dd q))$.
It has zero mean by linearity and $\avg V=0$.
Since $E_\eps g=(\xi\chi(\xi))'g+\eps\xi\chi(\xi)\TT(g(y))$,
$(L-V)/\eps-W$ is a mean-zero profile linear in $V$ up to
$O_*(\eps e^{-c_*\xi})$.
The heat equation for $V$ gives, with the parallel surface Laplacian,
\[
 \eps(\Dt)_{\rm phys}L
 =(\partial_s-\nu\partial_{\xi\xi})\frac{L-V}{\eps}
   -\nu(\Delta r)\partial_\xi L
   +\eps(\partial_t-\nu\Delta_{\rm tan})L .
\]
Taylor expansion at the wall gives $(z+L)_{\rm tan}=h+V+O_*(\eps(1+\xi))$ also after tangential differentiation. Solenoidality and no slip give
\[
 \eps^{-1}(z+L)\cdot N
 =-\int_0^\xi (I-N\otimes N):D(z+L)\,\dd q
 =-\int_0^\xi\Div_\Sigma(h+V)\,\dd q+O_*(\eps(\xi+\xi^2)).
\]
The colon denotes the Frobenius inner product. Since the tangential derivatives are bounded, the first equality gives $(z+L)\cdot N=O_*(\eps\xi)$. At depth $\eps q$, both the curvature term $(\Delta r)((z+L)\cdot N)$ and the error from replacing the surface metric by its value at the wall are therefore $O_*(\eps q)$. Exponential decay of $\partial_\xi L$ absorbs the polynomial factor. Thus $a,W$ do not enter the leading convection term, proving \eqref{eq:triangular}. The same bounds
hold for uniformly bounded smooth families with common decay and
finite frequency set. In particular, the term of order $\eps^2$
in $z$ in \eqref{eq:zeta0} may be replaced by $\eps^2$ times any
uniformly smooth solenoidal field tangent to $\Sigma$ with fixed finite
spectrum. Its trace lift is of order $\eps^2$ and hence contributes only
$O_*(\eps e^{-c_*\xi})$ to the scaled heat term. The normal integral
above gives the same bound for the change in convection.

In the mean, the linear terms in $V$ vanish, including the curvature
term and $Y|_\Sigma\cdot N\,\partial_\xi V$. Thus, using covariant
derivatives on $\Sigma$,
\begin{equation}\label{eq:wallmean}
 \avg{R_0(0,0)}=
 \left\langle\nabla^\Sigma_{h+V}V+\nabla^\Sigma_V h
       -V_\xi\int_0^\xi\Div_\Sigma(h+V)\,\dd q\right\rangle .
\end{equation}

\emph{Correction.}
For a tangential source $R$ solve with decay at infinity
\begin{equation}\label{eq:wallsolve}
 (\partial_s-\nu\partial_{\xi\xi})\delta W=-R,\qquad
 \delta W(0)=\avg{\delta W(0)} .
\end{equation}
The mean is $\avg{\delta W}(\xi)=\nu^{-1}\int_\xi^\infty(q-\xi)\avg R(q)\,\dd q$. For $k\ne0$ convolve the odd extension of $-R_k$ with $e^{-\alpha_k|\xi|}/(2\nu\alpha_k)$. For fixed finite spectra these formulas preserve exponential decay at a smaller rate. Time and surface derivatives commute with the integrals, and the equation supplies higher normal derivatives up to the wall.

First take $R=R_0(0,0)$ and set $W=\delta W$. In \eqref{eq:wallmean}
only pairs $k,-k$ remain. For $k>0$ rescale $\xi$ by $1/\sqrt k$.
The exponentials in \eqref{eq:V} then have fixed decay rates, and
the factors from $V_\xi$ and the normal integral cancel. Thus
$\xi\,\dd\xi$ contributes $1/k$ and the remaining integrals are
bounded by fixed exponential moments times $\beta_k^2$. Hence
\[
 \norm{W(0)}_{C^1_t C^3_y}\le C\sum_{k>0}\frac{\beta_k^2}{k}\le C\rho^2 .
\]
Solve \eqref{eq:slow} from $b$ with trace $-W(0)$ and drift $M$.
Stability and smoothness follow from Appendix~\ref{sec:local},
\eqref{eq:cost} and $E_1W(0)=O(\rho^2)$ in $\EE$.

For any smooth solenoidal $a$ with this trace we have $R_0(a,W)=0$, so
\begin{equation}\label{eq:both}
 R_\eps(a,W)=O_*(\eps e^{-c_*\xi}),\qquad
 d_\eps-a-Y=\eps^{-1}\chi[V]_\eps+O_*(\eps+e^{-c_*r/\eps}).
\end{equation}
Apply \eqref{eq:wallsolve} again, this time to the actual remainder
$R=R_\eps(a,W)$. Then $\delta W=O_*(\eps e^{-c_*\xi})$.
Since $z,L$ are affine in $(a,W)$, the remainder in \eqref{eq:triangular} is at most quadratic along any line of compatible pairs with uniformly bounded profiles on $[-1,1]$. Evaluation at $0,\pm1$ bounds each coefficient by $O_*(\eps e^{-c_*\xi})$, so a step $\eta$ changes the remainder by $O_*(|\eta|\eps e^{-c_*\xi})$. A step of size $\eps$ in the bounded direction $(-E_1\delta W(0),\delta W)/\eps$ preserves compatibility and gives, by \eqref{eq:wallsolve},
\[
 \begin{aligned}
 R_\eps(a-E_1\delta W(0),W+\delta W)
 &=R_\eps(a,W)+(\partial_s-\nu\partial_{\xi\xi})\delta W
     +O_*(\eps^2e^{-c_*\xi})\\
 &=O_*(\eps^2e^{-c_*\xi}).
 \end{aligned}
\]
By \eqref{eq:zeta0} the increment $\delta z+\delta L$ and its tangential derivatives
are $O_*(\eps^2)$. The increment is solenoidal and vanishes at the wall,
so integration along the normal gives $(\delta z+\delta L)\cdot N=O_*(\eps^3\xi)$.
The product of this normal component with $\eps^{-1}\partial_\xi L$ is $O_*(\eps^2e^{-c_*\xi})$.
The slow equation changes by $O_*(\eps)$ and both corrections vanish near the time endpoints.

After $j=1,2$ corrections the physical layer residual is bounded by
$C_*\eps^{j-2}e^{-c_*r/\eps}$. Its $L^2$ norm is $O_*(\eps^{j-3/2})$
and its $\VV'$ norm is $O_*(\eps^{j-1/2})$ by pairing with $\phi/r$
and using Hardy's inequality. Taking $j=2$ and adding the bulk error
proves \eqref{eq:resbound}. Since the second correction changes
$d_\eps$ by $O_*(\eps)$, \eqref{eq:both} and \eqref{eq:lacunary} give
\eqref{eq:hardycoef}. Scaled differentiation gives \eqref{eq:large}.
\hfill$\square$

\section{Averaged energy bounds and continuation of strong solutions}\label{sec:rapid}
We compare a solution with a smooth field whose residual is known.
This allows us to use the same estimate for the two corrections in
Proposition~\ref{prop:comparison} and for the single correction in
Appendix~\ref{sec:transfer}.

\subsection{A uniform energy estimate}\label{sec:average}
Fix $M_0$ and choose the profiles in Proposition~\ref{prop:spatial}.
Let $G$ be smooth, solenoidal and periodic in $s$, with $G-J$ a harmonic
gradient and $\avg G=J$. For smooth $\zeta_\eps\in\EE_0$, define $d_\eps$ by \eqref{eq:ddef} and set $R=P\NN_\eps(\zeta_\eps)$.
For each $\rho$, fix the path $a$ and the profiles before varying $\eps$.

\begin{lemma}\label{lem:average}
With $G$ and $\zeta_\eps$ as above, assume \eqref{eq:hardycoef}
for a smooth path $a$. Let $v$ solve $P\NN_\eps(v)=0$ with zero Dirichlet trace on
$[0,t_*]\subset[0,\tau]$, either strongly or in
$C_w([0,t_*];\HH)\cap L^2(0,t_*;\VV)$ with the energy inequality from zero.
Set $w=v-\zeta_\eps$, $x=\norm w_2$ and $y=\norm w_\VV$.
Assume $x(0)+\norm R_{L^2(0,t_*;\VV')}$ is bounded by a prescribed constant.
For small $\rho$ and then small $\eps$, the following bound holds for every
measurable $U:(0,t_*)\times D\to\R^d$ for which the exponent is finite.
\begin{equation}\label{eq:averagebound}
\begin{aligned}
 \sup_{[0,t_*]}x^2+\int_0^{t_*} y^2\,\dd t
 &\le C\big(x(0)^2+\norm R_{L^2(0,t_*;\VV')}^2\big)\\
 &\quad{}\times\exp\!\left(C\int_0^{t_*}
  \big(\norm{DM_0}_\infty+\norm{U+Y}_\infty^2+\norm{a-U}_4^8\big)\,\dd t\right).
\end{aligned}
\end{equation}
Here $C=C(D,\nu)$. The threshold for $\eps$ may depend on the fixed
profiles, $a,Y$ and the prescribed bound, uniformly in $t_*$ and $v$.
\end{lemma}

\begin{proof}
\emph{The relative energy inequality.}
Since $\zeta_\eps-\ell_\eps+Y-d_\eps$ is a gradient, subtraction in
\eqref{eq:shifted} and $\RR(\nabla p,w)=0$ give
\begin{equation}\label{eq:w}
 w_t+\nu Aw+[\eps^{-1}A_H+A_G]_\eps w+
 P\Div(w\otimes w+w\otimes d_\eps+d_\eps\otimes w)=-R .
\end{equation}
Indeed $\RR(w,d_\eps)+\RR(d_\eps,w)$ differs from the two mixed
divergences by $-\nabla(w\cdot d_\eps)$.

For $0\le t\le t_*$ we claim that
\begin{equation}\label{eq:relative}
 \tfrac12 x(t)^2+\nu\int_0^t y^2\,\dd\sigma
 \le\tfrac12 x(0)^2+
 \int_0^t\!\left(((w\cdot\nabla)w,\zeta_\eps+Y)-\avg{R,w}\right)\dd\sigma .
\end{equation}
For strong solutions this is equality by \eqref{eq:w} and \eqref{eq:sym}.
For weak solutions, test the equation for $v$ with $\zeta_\eps$
and the comparison equation with $v$. Their sum gives the increment
of $(v,\zeta_\eps)$ by time cutoffs and weak continuity. Subtract this
identity from the sum of the energy relations. The common force cancels
and the extra source $R$ for the comparison leaves $-\avg{R,w}$.
The remaining spatial terms are precisely those of \eqref{eq:w}
paired with $w$. This is pointwise algebra for two $\VV$ fields at
almost every time, using that self-convection has zero pairing with
its own velocity. Thus \eqref{eq:sym} gives \eqref{eq:relative}
without testing the weak equation with $v$.

\emph{Translation by a fraction of a period.}
Although $\avg H=0$, $w$ varies over a fast period. We compute its first-order variation to recover the drift $M$ in \eqref{eq:relative}.
On $[0,t]$ put $N_t=\sup x+\norm y_{L^2}+\norm R_{L^2_t\VV'}$.
We work first with $\norm y_{L^2}$ below a fixed threshold, allowing
$O_*,o_*$ to depend on it. For $0\le h\le2\pi$ and any profile $X$ write
\[
 w^h(\sigma)=w(\sigma+\eps^2h),\qquad
 X^h(\sigma)=X(\sigma,\sigma/\eps^2+h)
\]
where defined. Use $[0,t-2\pi\eps^2]$ for increments, taking this interval to be empty if $t<2\pi\eps^2$.
Integrating \eqref{eq:w} and using $K_s=H$ gives
\[
 w^h-w=-\eps A_{K^h-K^0}w+e_h,\qquad
 \norm{e_h}_{L^1_\sigma\VV'}\le C_*\eps
 \left(\eps N_t+\sup_q\norm{w^q-w}_{L^1_\sigma\HH}\right),
\]
where $q$ ranges over $[0,2\pi]$. Indeed, apart from the fast transport,
$w_t$ is $O_*(N_t)$ in $L^1_\sigma\VV'$ since
$\norm{d_\eps\otimes w}_2\le C_*\norm{w/r}_2\le C_*y$
and $\norm{w\otimes w}_2\le Cy^2$. Integration over each time increment
gains a factor $\eps^2$ by Fubini. In the fast term
$-\eps\int_0^h A_{H^q}w^q\,\dd q$ we have frozen the slow time in
$H$ with an error of $O_*(\eps^3 N_t)$. Replacing $w^q$ by $w$ gives the
second error above since $\norm{A_{H^q}z}_{\VV'}\le C_*\norm z_2$
by integration by parts.

Pairing the increment with itself gives
\[
 \norm{w^h-w}_2^2\le C_*\eps^2 y^2+2\norm{e_h}_{\VV'}\norm{w^h-w}_\VV .
\]
Taking square roots and using H\"older, we obtain
\[
 \sup_h\norm{w^h-w}_{L^{4/3}_\sigma\HH}^2
 \le C_*\eps^2 N_t^2+C N_t\sup_h\norm{e_h}_{L^1_\sigma\VV'} .
\]
Substitution and Young's inequality give $w^h-w,e_h=O_*(\eps N_t)$
in $L^{4/3}_\sigma\HH$ and $e_h=O_*(\eps^2 N_t)$ in $L^1_\sigma\VV'$.

Set $B_X=DX+DX^\top$ and suppose $N_t>0$. Since $PB_{H^h}w$ need not lie in $\VV$,
we use compactness. On $\{y\le mN_t\}$, Rellich and periodicity give a fixed
finite subset of $\VV$ approximating $PB_{H^h}w/N_t$ within $1/m$ in $\HH$.
On $\{y>mN_t\}$, of measure at most $m^{-2}$, we use H\"older's inequality.
Combining both bounds on $e_h$ gives, uniformly in $h$ and $t$,
\[
 (\eps N_t^2)^{-1}\int |(e_h,B_{H^h}w)|\,\dd\sigma
 \le C_*(m^{-1/2}+m^{-1})+C_{*,m}\eps ,
\]
with $C_{*,m}$ independent of $\eps$. Letting $\eps\downarrow0$ and then $m\to\infty$ gives $o_*(\eps)N_t^2$ for the integral.

\emph{Averaging.}
Translate time by $\eps^2 h$ and average in $h$. By \eqref{eq:sym},
\[
 \begin{aligned}
 \int_0^t(A_{H^0+\eps G^0}w,w)\,\dd\sigma
 &=\tfrac12\int\avg{(B_{H^h+\eps G^h}w^h,w^h)}_h\,\dd\sigma
       +O_*(\eps^2 N_t^2)\\
 &=\eps\int\big((A_Jw,w)-\avg{(A_Kw,B_Hw)}\big)\,\dd\sigma
       +o_*(\eps)N_t^2 .
 \end{aligned}
\]
Both integrals on the right are over the common interval. The first
error comes from the ends and the slow time in the profiles.
For the second equality expand at $w$. Since $\avg H=0$ and $\avg G=J$,
the term involving $K^0$ drops out. The bound on $(e_h,B_{H^h}w)$
handles the linear error. The quadratic error is $O_*(\eps^{4/3}N_t^2)$
by interpolating the increment between $L^{4/3}_\sigma\HH$ and
$L^\infty_\sigma\HH$.

For smooth $w\in\VV$, $H$ and $A_Kw$ are tangent to $\Sigma$. Polarizing \eqref{eq:sym} gives
\[
 (A_Kw,B_Hw)=(A_H A_Kw,w)+(A_Hw,A_Kw).
\]
For fixed $w$, $K_s=H$ makes the last term $\tfrac12\partial_s\norm{A_Kw}_2^2$. Thus \eqref{eq:meantransport} gives $\avg{(A_Kw,B_Hw)}=(A_{J-M}w,w)$, also for $w\in\VV$ by density. Division by $\eps$ leaves $(A_Mw,w)$. It is bounded
by $C_*x^2$, so restoring the omitted interval contributes $O_*(\eps^2 N_t^2)$.

\emph{Absorption.}
By \eqref{eq:sym} we may therefore replace $\zeta_\eps+Y$ in
\eqref{eq:relative} by $d_\eps+M$ up to an error $o_*(1)N_t^2$. By \eqref{eq:cost},
\eqref{eq:hardycoef} and Hardy's inequality,
\[
 \big|((w\cdot\nabla)w,d_\eps+M-a-Y-M_0)\big|
 \le(C\rho+C_*\eps)\norm{w/r}_2\,y\le(C\rho+C_*\eps)y^2 .
\]
Integrate the $M_0$ term by parts and split $a+Y=(U+Y)+(a-U)$.
Since $\norm w_4\le C x^{1/4}y^{3/4}$, the remaining convection is bounded by
\[
 \norm{DM_0}_\infty x^2+\norm{U+Y}_\infty xy+C\norm{a-U}_4 x^{1/4}y^{7/4}.
\]
Young's inequality gives the power $\norm{a-U}_4^8$ and bounds
$|\avg{R,w}|$ by $\nu y^2/8+C\norm R_{\VV'}^2$.

Take the supremum over end times up to $t$. For small $\rho$ and then
small $\eps$ we absorb the terms in $\sup x^2$ and $\int y^2$ from
$o_*(1)N_t^2$, retaining half the dissipation. Gronwall gives
\eqref{eq:averagebound} up to $t$. For $U=-Y$ the bound is independent
of the temporary threshold. Choose its square above this bound before
fixing $\eps$. Continuity of $\int_0^t y^2$ excludes first contact,
so the estimate holds up to $t_*$ for every admissible $U$.
\end{proof}

\subsection{Continuation of strong solutions}\label{sec:strong}

\begin{proposition}\label{prop:strong}
With the choices of Proposition~\ref{prop:comparison}, first take $\rho$ sufficiently small, then $\eps$ sufficiently small for the fixed profiles. The projected equation $P\NN_\eps(v)=0$ with zero Dirichlet trace and $v(0)=b$ has a strong solution on $[0,\tau]$. Its difference $w=v-\zeta_\eps$ satisfies
\begin{equation}\label{eq:strongerror}
 \sup_{[0,\tau]}\norm w_2^2+\int_0^\tau\norm{\nabla w}_2^2\dd t
 \le C_*\eps^2,\qquad
 \sup_{[0,\tau]}\norm{\nabla w}_2^2\le C_* .
\end{equation}
In particular $\norm{v(\tau)-a(\tau)}_4\le C_*\eps^{1/4}$.
\end{proposition}

\begin{proof}
Local strong solvability follows from Appendix~\ref{sec:local}. On every
interval of strong existence, Lemma~\ref{lem:average} with $U=-Y$,
\eqref{eq:resbound} and $w(0)=0$ give the first bound in
\eqref{eq:strongerror}. All linear terms in \eqref{eq:w} except
$w_t+\nu Aw$ are bounded in $L^2_{t,x}$ by $C_*\eps^{-1}\norm w_{L^2_t\VV}\le C_*$.
Indeed, when the derivative falls on $d_\eps$, \eqref{eq:large} and
Hardy's inequality give
\[
 \norm{w\cdot\nabla d_\eps}_2\le\norm{w/r}_2\norm{r\nabla d_\eps}_\infty
 \le C_*\eps^{-1}\norm w_\VV .
\]
Since $w(0)=0$, testing with $Aw$ gives a uniform Stokes bound on $[0,t]$. By \eqref{eq:resbound} and \eqref{eq:prod},
\[
 \norm w_{\EE_0}
 \le C_*+C\norm w_{L^\infty_t L^3_x}\norm w_{\EE_0}
 \le C_*\big(1+\sqrt\eps\,\norm w_{\EE_0}^{3/2}\big),
\]
since $\norm w_3^2\le C\norm w_2\norm w_\VV\le C_*\eps\norm w_\VV$.
The $\EE_0$ norm on $[0,t]$ starts at zero and is continuous in $t$.
For small $\eps$ the last bound excludes the value $2C_*$. As $\zeta_\eps$ is smooth for fixed $\eps$,
this proves the second bound and gives continuation to $\tau$. There $\zeta_\eps=a$ and
$\norm w_4\le C\norm w_2^{1/4}\norm w_\VV^{3/4}$.
\end{proof}

\section{Control to free trajectories}\label{sec:joining}
\subsection{Uniform estimates for initial data in \texorpdfstring{$\VV(D)$}{V(D)}}
To join two free trajectories in Section~\ref{sec:join}, we first obtain uniform estimates for Theorem~\ref{thm:main} over bounded families of data and background flows.

\begin{proposition}\label{thm:uniform}
Let $B$ be an open ball with $\overline B\subset D$, fix $S,R>0$, and consider a family of solenoidal fields in $C^\infty([0,S]\times\overline D)^d$ with uniform bounds on all derivatives. Then there exist a compact subset of $(0,3S/4)\times B$ and positive constants $C$ and $\{C_m\}_{m\ge0}$ such that for every $Y$ in this family and every $v_0\in\VV(D)$ with $\norm{v_0}_\VV\le R$, one can choose $(g,v,p)$ as in Theorem~\ref{thm:main} with $T=S$ so that $v=0$ on $[3S/4,S]\times D$, $\supp g$ lies in that compact subset, and
\begin{equation}\label{eq:uniform}
 \norm v_{\EE_0}+\norm{\nabla p}_{L^2_{t,x}}\le C\norm{v_0}_\VV,
 \qquad \norm g_{C^m}\le C_m\norm{v_0}_2\quad\textup{for all integers }m\ge0.
\end{equation}
Here the compact subset and $C$ depend only on $D,\nu,B,S,R$ and the derivative bounds of the family, while $C_m$ also depends on $m$.
\end{proposition}

\begin{proof}
Evolve freely on a fixed short interval $[0,l]$ with $l<S/4$.
Appendix~\ref{sec:local} gives $\norm v_{\EE_0}\le C\norm{v_0}_\VV$.
The energy inequality and Gronwall give
$\int_0^l\norm{v(s)}_\VV^2\,\dd s\le C\norm{v_0}_2^2$.
Choose $s$ with $\norm{v(s)}_\VV^2$ at most its average. Since
$\sup_{[0,l]}\norm v_\VV\le CR$, we may take $l$ small enough
to apply the same local estimate from $s$ to $l$. Thus
\begin{equation}\label{eq:gain}
 \norm{v(l)}_\VV\le C\norm{v(s)}_\VV\le C l^{-1/2}\norm{v_0}_2 .
\end{equation}
At time $l$ smoothing also bounds $v(l)$ uniformly in $H^2$.
Thus the pairs $(v(l),Y(l+\cdot))$ on the next $S/2$ have compact
closure in $\VV\times C^\infty$ by Rellich and Arzel\`a--Ascoli.

At each pair in this closure use Theorem~\ref{thm:main} to reach
zero in time $S/4$. By stability the same force on a neighborhood
bounds the $\EE_0$ norm and brings the endpoint below the uniform
threshold of Lemma~\ref{lem:small} for the next $S/4$.
Take a finite subcover and finish with that lemma. For all sufficiently
small $\norm{v_0}_2$, \eqref{eq:gain} allows the lemma alone over
$S/2$ and yields the linear bounds directly. For the other data the
uniform bounds imply the linear ones since $\norm{v_0}_2$ is bounded
below and $\norm{v_0}_2\le C\norm{v_0}_\VV$.

After translation by $l$ the finite union of the compact support sets
lies in $(0,3S/4)\times B$ since $l<S/4$. Extend by rest from $l+S/2$. The forces vanish
near the joins, so the path is smooth for positive times. Applying $I-P$ to
\eqref{eq:pert} gives the pressure bound by \eqref{eq:prod} and
$\norm{v_0}_\VV\le R$.
\end{proof}

For a fixed smooth free trajectory $\widehat u$ on $[0,S]$ and
$\norm{u_0}_\VV\le R$, \eqref{eq:uniform} gives a control reaching
$\widehat u$ with $\norm g_{L^2_{t,x}}\le C\norm{u_0-\widehat u(0)}_2$, where $C$ depends only on $D,\nu,B,S,R$ and $\widehat u$.

\subsection{Proof of the joining theorem}\label{sec:join}
\begin{proposition}\label{prop:joinquant}
Let $B$ be an open ball with $\overline B\subset D$, and fix $R>0$ and $S\in(0,T]$. Then there exist a compact subset of $(0,S)\times B$ and positive constants $C$ and $\{C_m\}_{m\ge0}$ such that for any free Leray--Hopf solutions $u^-,u^+$ on $[0,T]$ with $\norm{u^\pm(0)}_2\le R$ and any interval $J=[a,b]\subset[0,T]$ of length $S$, there exist $p,q$ with $a+S/8<p<q<a+S/2$, a control $g\in C_c^\infty((p,q)\times B)^d$, and a Leray--Hopf solution $u$ of \eqref{eq:NS} satisfying
\[
 u=u^-\ \textup{on }[0,p]\times D,\qquad u\in\EE_0((p,q),D),\qquad
 u=u^+\ \textup{on }[q,T]\times D,
\]
such that the translated control $g(a+\cdot,\cdot)$ is supported in that compact subset and
\begin{equation}\label{eq:joining}
 \begin{aligned}
 \norm g_{C^m}&\le C_m\norm{u^--u^+}_{L^2(J;\HH(D))}\quad\textup{for all integers }m\ge0,\\
 \norm g_{L^2_{t,x}}&\le C\norm{u^--u^+}_{L^2(J;\HH(D))}\le 2C\sqrt S\,R .
 \end{aligned}
\end{equation}
Here the compact subset and $C$ depend only on $D,\nu,B,S,R$, while $C_m$ also depends on $m$.

Moreover, for every $u_0\in\VV(D)$ and every free Leray--Hopf solution $u^+$ on $[0,T]$, there exist $g\in C_c^\infty((0,T)\times B)^d$ and a strong solution $u\in\EE_0((0,T),D)$ of \eqref{eq:NS} with $u(0)=u_0$ such that $u=u^+$ on $[T-\delta,T]\times D$ for some $\delta\in(0,T)$ if and only if $u^+\in\EE_0((t_0,T),D)$ for some $t_0\in[0,T)$.
\end{proposition}
Theorem~\ref{thm:join} follows on taking $S=b-a$ and $R$ large enough to contain both initial energies.
\begin{proof}[Proof of Proposition~\ref{prop:joinquant}]
We first find an interval on which both free solutions are smooth.
Call $s$ good if the free solution $w$ belongs to $\VV$ at $s$ and its
energy inequality holds from $s$. Almost every time is good.
For $s=0$ or any good time $s$ and any free strong solution $U$ on $[s,t]$, we have
\begin{equation}\label{eq:comparefree}
 \norm{w(t)-U(t)}_2^2\le \norm{w(s)-U(s)}_2^2
 \exp\left(\nu^{-1}\int_s^t\norm{U(r)}_\infty^2\,\dd r\right).
\end{equation}
Indeed, use \eqref{eq:relative} with $Y=0$ and zero forcing.
The cross tests extend by approximation since $\EE_0\hookrightarrow
L^2_t L^\infty_x$ and $w\in L^\infty_t L^2_x\cap L^2_t\VV$.
For $z=w-U$ use $2|((z\cdot\nabla)z,U)|\le
\nu\norm z_\VV^2+\nu^{-1}\norm U_\infty^2\norm z_2^2$ and Gronwall.
In particular $w$ agrees with its local strong solution at a good
restart. Every time inside that strong interval is good, by subtracting
the energy equality up to that time from the inequality starting at $s$.

By energy, choose a common good time $s\in(a+S/8,a+S/4)$ with
$\norm{u^-(s)}_\VV^2+\norm{u^+(s)}_\VV^2\le 16R^2/(\nu S)$.
By Appendix~\ref{sec:local}, for some common $0<l<S/4$, both solutions
are uniformly bounded in $\EE_0((s,s+l),D)$ and all their derivatives
are uniformly bounded on $[p,q]\times\overline D$, where $[p,q]=[s+l/4,s+3l/4]$.

To join the two trajectories, we
apply Proposition~\ref{thm:uniform} on $[p,q]$ with $Y=u^+$ and
$v(p)=u^-(p)-u^+(p)$. Averaging \eqref{eq:comparefree} with $U=u^+$
over starting times in $[s,p]$ and using $p-s=l/4$, we obtain
\[
 \norm{v(p)}_2^2\le \frac4l
 \exp\left(\nu^{-1}\int_s^p\norm{u^+(r)}_\infty^2\,\dd r\right)
 \int_s^p\norm{u^-(r)-u^+(r)}_2^2\,\dd r .
\]
The uniform $\EE_0$ bound and $\EE_0\hookrightarrow L^2_tL^\infty_x$
control the exponential. Hence \eqref{eq:uniform} gives
\[
 \norm g_{C^m}\le C_m\norm{v(p)}_2\le C_m'\norm{u^--u^+}_{L^2(J;\HH)} .
\]
The $C^0$ bound and energy give the second line of \eqref{eq:joining}.
Take $[S/8,S/2]$ times the spatial projection of the compact set
for length $l/2$ as the common translated support set.

Join $u^-$, $u^++v$ and the prescribed $u^+$ at $p,q$.
Matching traces cancel the time boundary terms. On every interval
starting at an admissible time, add the energy inequalities on the
outer pieces and the energy equality on the middle piece, restricted
to that interval. This is valid since $q$ is good for $u^+$.

It remains to consider strong solutions.
Necessity follows by restriction. Conversely, choose $t_0<p<q<T$.
The target is smooth on $[p,q]$ by Appendix~\ref{sec:local}.
Drive $u_0$ to zero before $p$ by Theorem~\ref{thm:main} with $Y=0$,
wait at zero, and apply the same theorem on $[p,q]$ with $Y=u^+$
and $v(p)=-u^+(p)$. Continue with $u^+$ up to $T$. The pieces agree
in $\VV$ at the joins and hence give a path in $\EE_0$.
If $t_0=0$, $q$ can be arbitrarily early.
\end{proof}

\paragraph{Initial distance.}
If either initial velocity is bounded in $\VV$, choose $J=[0,S]$ with
$S$ the smaller of a prescribed $\delta\in(0,T]$ and half the uniform
existence time for strong solutions with this bound. Comparing with
the strong solution from time zero in \eqref{eq:comparefree} yields
$\norm g_{C^m}\le C_m\norm{u^-(0)-u^+(0)}_2$, with constants also
depending on the bound and $\delta$. If $S$ is chosen using the $\VV$ bound on $u^-(0)$,
the joined solution is strong on $[0,q]$. For a fixed smooth target we may take $S=\delta$ directly.
For general Leray--Hopf solutions, \eqref{eq:joining} uses the distance between the trajectories on $J$.

\paragraph{A common applied force.}
If both trajectories have the same smooth force $F$, the joining
assertion and \eqref{eq:joining} apply to the additional control $g$
in $F+g$, with $R$ replaced by $R_F$ where
$R_F^2=R^2+\nu^{-1}\norm F_{L^2(0,T;\VV')}^2$.
Indeed, Young's inequality gives
$\norm{u^\pm(t)}_2^2+\nu\int_0^t\norm{u^\pm}_\VV^2\,\dd r\le R_F^2$.
Use $32R_F^2/(\nu S)$ at the common restart. The force cancels in
the comparison and perturbation equations, and its work adds across
the joins. The constants and support set may now depend on $T$ and
the smooth bounds for $F$.

\paragraph{Exact reachable sets.}
For fixed $D,\nu$ consider either the Leray--Hopf class with
$u_0\in\HH$ or the strong class with $u_0\in\VV$.
For every $T>0$ and every open ball $B$ with $\overline B\subset D$ the terminal states attainable by
$C_c^\infty((0,T)\times B)^d$ controls are exactly
\[
 \{z(h): h>0,\ z\text{ is a free solution on }[0,h]
               \text{ in the chosen class}\}.
\]
Thus the set is independent of $u_0,T,B$. Indeed, the force vanishes
on a final interval, where we can restart at a good time.
Conversely, translate a final piece of $z$ of length $\delta<T$
to $[T-\delta,T]$, starting at a good time. Drive $u_0$ to rest
before $T-\delta$ by Theorem~\ref{thm:join} with $u^+=0$ in the Leray--Hopf class, or by Theorem~\ref{thm:main} with $Y=0$ in the strong class.
On the remaining interval apply Theorem~\ref{thm:join} from zero
to the translated path in the chosen class. The traces match at
the join, and in the weak case the energy inequalities add.

\section{Control by a force acting in one direction}\label{sc:approx}
Fix $S>0$. Throughout this section, $d=3$, $Y=0$ and $\mathcal D_B=C_c^\infty((0,S)\times B)$. By an orthogonal change of coordinates take the control direction to be $e_3$. All forces below are physical forces before applying $P$.

\subsection{Reduction to approximation in \texorpdfstring{$L^4$}{L4}}\label{sc:reduction}
The following approximation suffices for both assertions of Theorem~\ref{thm:scalar}.
\begin{proposition}\label{sc:endpoint}
Let $u\in\EE_0$ solve \eqref{eq:NS} on $[0,S]$ with $g\in\mathcal D_B^3$. For every $\gamma>0$ there exist $q\in\mathcal D_B$ and a strong solution $v$ from the same datum with force $e_3q$ such that $\norm{v(S)-u(S)}_4<\gamma$.
\end{proposition}

\begin{proof}[Proof of Theorem~\ref{thm:scalar}]
For part (i), start with $u_0\in\VV$. Given $u_1\in\HH$ and $\eta>0$, choose a target in $\VV$ within $\eta/3$ of $u_1$ in $L^2$. Corollary~\ref{cor:density} and its proof give a strong solution driven by a smooth vector force compactly supported in $(0,T)\times B$. Its terminal velocity lies within $\eta/3$ of this target in $L^2$. Apply Proposition~\ref{sc:endpoint} with $\gamma=\eta/(3|D|^{1/4})$, where $|D|$ denotes the Lebesgue measure of $D$. H\"older's inequality gives the desired terminal bound. For $u_0\in\HH$ follow a free Leray--Hopf solution to a time $s\in(0,T/2)$ at which its value belongs to $\VV$ and its energy inequality restarts. Use the strong construction on $[s,T]$ and concatenate the energy inequalities. The force extends by zero before $s$.

For part (ii) fix the small-data threshold of \cite[Theorem~1]{CL} on the ball $B$ and normalized interval of length $\nu T/2$. Under $\sigma=\nu(t-T/2)$, $u=\nu v$ and $p=\nu^2\pi$, this gives a positive threshold for $\norm{u(T/2)}_\VV$. The physical control is $f(t,x)=\nu^2\widetilde f(\sigma,x)$, where $\widetilde f$ is the normalized control. For the local solution, the bounds in $L^\infty_t\VV\cap L^2_tH^2$ and Sobolev embedding give
\[
 \norm{u\cdot\nabla u}_{L^2_{t,x}}
 \le \norm{u}_{L^\infty_tL^3_x}\norm{\nabla u}_{L^2_tL^6_x}<\infty .
\]
The projected equation gives $u_t\in L^2_{t,x}$, hence $u\in\EE_0$.
Equation~\eqref{eq:NS} then gives $\nabla p_u\in L^2_{t,x}$.

Set $S=T/3$. Choose $\beta>0$ by Lemma~\ref{lem:small} so that a datum in $\VV$ of $L^4$ norm below $\beta$ at $S$ evolves freely below the local threshold at $T/2$. By Theorem~\ref{thm:main} with $Y=0$ there is a smooth vector control driving the solution to zero by $S$. Apply Proposition~\ref{sc:endpoint} with $\gamma=\beta$, evolve freely to $T/2$, and use the local vertical control on $[T/2,T]$. The traces match in $\VV$, the concatenated solution belongs to $\EE_0$, and the physical force has the prescribed direction throughout.
\end{proof}

\begin{corollary}\label{sc:cor}
Under the hypotheses of Theorem~\ref{thm:scalar}, for every $u_0\in\HH(D)$ there exist $f\in L^2((0,T)\times B)$ and a Leray--Hopf solution with force $\mathbf1_B f e$, initial value $u_0$, and $u(T)=0$. The solution is strong on $[s,T]$ for some $0<s<T/2$.
\end{corollary}
\begin{proof}
Choose $s\in(0,T/2)$ along a free solution as in the proof of Theorem~\ref{thm:scalar}\textup{(i)}.
Apply Theorem~\ref{thm:scalar}\textup{(ii)} on $[s,T]$ and concatenate the solutions as in part~\textup{(i)}.
\end{proof}

\subsection{Oscillating controls}
We turn to the proof of Proposition~\ref{sc:endpoint}.
We use oscillations of bounded amplitude to produce quadratic stresses.
In Section~\ref{sc:torque} we increase the amplitude to retain the
interaction with the wall. Both approximations follow from the same
estimate.

Let $\eps=\delta^2$, so $[\,\cdot\,]_\eps$ sets $s=t/\delta^4$ and
$\xi=r/\delta^2$. Let $Z$ be a real trigonometric polynomial
of mean zero in $s$, with coefficients in $e_3\mathcal D_B$. The spectrum and a compact set containing the supports are fixed.
The coefficients may depend on $\delta$ but are uniformly bounded
with all their time and space derivatives. Set $H=PZ$,
$h=\Tr H$ and $G=\mathcal G V$ as in Section~\ref{sec:bulk}.
\begin{lemma}\label{sc:osc}
Let $u,g$ be as in Proposition~\ref{sc:endpoint}. Suppose
$g_\delta\in\mathcal D_B^3$ satisfies
\begin{equation}\label{sc:applied}
 g_\delta=g+\delta^{-1}(\Dt)[Z]_\eps+
 \delta^{-2}\avg{\RR(H,H)}+\avg{\RR(H,G)}
 +O_{L^\infty_tL^2_x}(\delta).
\end{equation}
For all sufficiently small $\delta>0$ the strong solution $u_\delta$
from $u(0)$ with force $g_\delta$ exists up to $S$ and
$\norm{u_\delta(S)-u(S)}_4\le C\delta^{1/4}$.
\end{lemma}
\begin{proof}
\emph{Comparison.}
The two averages in \eqref{sc:applied} are supported in the control
cylinder since $\RR(H,X)=(DZ-DZ^\top)X$. To cancel the oscillatory
parts let $b$ be the periodic primitive of mean zero given by
\[
 \begin{aligned}
 \partial_s b={}&-P\big(\RR(H,H)-\avg{\RR(H,H)}\big)
 -\delta P\big(\RR(H,u)+\RR(u,H)\big)\\
 &-\delta^2 P\big(\RR(H,G)-\avg{\RR(H,G)}\big).
 \end{aligned}
\]
The right hand side has mean zero. All corrections are supported in a
fixed compact subinterval of $(0,S)$ where $u$ is smooth by
Appendix~\ref{sec:local}.

Here one application of \eqref{eq:wallsolve} suffices. Take $J=Y=0$
and use $L$ from \eqref{eq:zeta0} with
\[
 F=\delta V+\eps W,\qquad a=u-E_1 W(0),\qquad
 z=\delta H+\eps(a+\mathcal G F)+\eps^2 b .
\]
Then $U_\delta=\eps^{-1}[z+L]_\eps$ has zero trace. The wall calculation
applies with $\delta H,\delta V$ and $b$ fixed, since $b$ is smooth,
solenoidal and tangent and the force vanishes in the collar.

Here and below, positive constants $C,c_*$ may depend on the fixed profiles and $u$, but are independent of $\delta$.
Solve \eqref{eq:wallsolve} for $W$ with the actual source $R_\eps(u,0)$.
By \eqref{eq:triangular} this is $O(\delta e^{-c_*\xi})$, with mean
$O((\delta^2+\eps)e^{-c_*\xi})$ by \eqref{eq:wallmean}.
Hence $W=O(\delta e^{-c_*\xi})$ and $W(0)=O(\delta^2)$ independently of $s$.
The heat term cancels the entire source. Only the change in the
remainder of \eqref{eq:triangular} remains. The step from $(u,0)$
in the bounded direction $(-E_1W(0),W)/\delta$ has size $\delta$,
so this change is $O(\eps\delta e^{-c_*\xi})$ by Section~\ref{sec:wallcalc}.
Multiplication by $\eps^{-2}$ gives a physical residual of order
$\delta^{-1}e^{-c_*r/\eps}$ modulo gradients. Integration in the normal
variable with $\eps=\delta^2$ gives
\[
 \begin{aligned}
 \delta^{-1}\norm{e^{-c_*r/\eps}}_2 &\le C\delta^{-1}\eps^{1/2}=C,\\
 \delta^{-1}\norm{r e^{-c_*r/\eps}}_2 &\le C\delta^{-1}\eps^{3/2}=C\delta^2 .
 \end{aligned}
\]
Thus the layer contribution is bounded in $L^2_x$ and, by Hardy's
inequality applied to the test field, is $O(\delta^2)$ in $\VV'$.

In the interior,
\[
 z/\eps=\delta^{-1}H+a+\delta G+\eps\mathcal G W+\delta^2 b .
\]
The gradients $H-Z,G,\mathcal G W$ drop out of the projected heat
term and the first argument of $\RR$. In the second argument
$\delta G$ pairs with $\delta^{-1}H$ to give $\RR(H,G)$.
After subtraction of \eqref{sc:applied} and the equation for $u$,
the fast derivative $\delta^{-2}\partial_s b$ cancels exactly the
three centered terms in its definition with factors
$\delta^{-2},\delta^{-1},1$, respectively. Replacing $a$ by $u$ in
convection contributes $O(\delta^{-1}\delta^2)$, as do the products of
$\delta^{-1}H$ with $\eps\mathcal G W$ or $\delta^2 b$. Consequently
\[
 R_\delta=P\big((\Dt)U_\delta+\RR(U_\delta,U_\delta)-g_\delta\big),
 \qquad \norm{R_\delta}_{L^\infty_t\HH}+\delta^{-1}\norm{R_\delta}_{L^\infty_t\VV'}\le C .
\]
Also $|L|+\eps|DL|\le C\delta e^{-c_*r/\eps}$ by \eqref{eq:zeta0}.
Writing $U_\delta=u+\delta^{-1}[H]_\eps+D_\delta$, we obtain
\begin{equation}\label{sc:comparison}
 \norm{rD_\delta}_\infty\le C\delta,\qquad
 \norm{D_\delta}_\infty+\norm{r\nabla D_\delta}_\infty\le C/\delta .
\end{equation}
In particular $U_\delta\in\EE_0$ and $U_\delta=u$ near both time endpoints.

\emph{Stability.}
Put $w=u_\delta-U_\delta$, $x=\norm{w}_2$, $y=\norm{w}_\VV$. Then $w(0)=0$ and
\[
 w_t+\nu Aw+P\Div(w\otimes w+w\otimes U_\delta+U_\delta\otimes w)=-R_\delta .
\]
On any interval $[0,t]$ of strong existence on which $\norm{w}_3$ stays
sufficiently small, we have
\begin{equation}\label{sc:strong-bound}
 \norm{w}_{\EE_0((0,t),D)}\le C\big(1+\delta^{-1}\norm{y}_{L^2(0,t)}\big).
\end{equation}
Indeed, apply the estimate for the linearization at $u$ in
Appendix~\ref{sec:local}, uniform in $t$ by extending the source by
zero to $S$. Absorb $w\cdot\nabla w$ by \eqref{eq:prod}. The two terms
involving $U_\delta-u$ are bounded in $L^2_x$ by
$C\delta^{-1}(y+\norm{w/r}_2)\le C\delta^{-1}y$ by
\eqref{sc:comparison} and Hardy's inequality.

Since $\avg H=0$, we can estimate the large term in the energy
identity by averaging over translations as in Section~\ref{sec:average}.
On $[0,t]$ we obtain
\[
 \delta^{-1}\left|\int_0^t ((w\cdot\nabla)[H]_\eps,w)\,\dd\sigma\right|
 \le C\delta^3\norm{w}_{\EE_0}^2
 \le C\delta^3+C\delta\int_0^t y^2\,\dd\sigma .
\]
Indeed a translation by at most $2\pi\delta^4$ changes $w$ in
$L^2_{t,x}$ by at most $2\pi\delta^4\norm{w_t}_{L^2_{t,x}}$
on the common interval. The end intervals and the change in slow
time contribute $O(\delta^4\sup x^2)$ before division by $\delta$.
The last inequality follows from \eqref{sc:strong-bound}.

The contribution of $D_\delta$ is bounded pointwise by $C\delta y^2$
by \eqref{sc:comparison}, integration by parts and Hardy's inequality.
Since $|((w\cdot\nabla)u,w)|\le C\norm{\nabla u}_3xy$ and
$\norm{\nabla u}_3\in L^2(0,S)$ and $\norm{R_\delta}_{\VV'}\le C\delta$,
absorption and Gronwall give
$\sup x+\norm{y}_{L^2(0,t)}\le C\delta$. Now \eqref{sc:strong-bound}
gives $\sup y\le C$. Thus $\norm{w}_3^2\le Cxy\le C\delta$, precluding
first contact with the smallness threshold. For fixed $\delta$,
$U_\delta\in C_t\VV$, so the solution continues to $S$. Since
$U_\delta(S)=u(S)$, interpolation gives $\norm{w(S)}_4\le C\delta^{1/4}$.
\end{proof}

\subsection{Concentration at the wall}
\begin{lemma}\label{sc:trace}
For every nonempty open patch $U\subset\Sigma$ and every $\eta>0$,
some $f\in C_c^\infty(B)$ has
\[
 h=\Tr P(e_3 f),\qquad \norm{h}_{L^2(\Sigma)}=1,\qquad
 \norm{h}_{L^2(\Sigma\setminus U)}<\eta .
\]
\end{lemma}
\begin{proof}
It suffices to use $f\in C_c^\infty(D)$. Indeed, if a continuous
linear functional on $L^2(\Sigma)^3$ annihilates the traces from $B$,
its composition with $f\mapsto\Tr P(e_3 f)$ is a harmonic distribution
in $D$, since $P(e_3\Delta f)=e_3\Delta f-\nabla\partial_3 f$ has
zero trace. This distribution vanishes in $B$, hence throughout
$D$. Thus the two ranges have the same closure.

Fix $y\in U$ and take nonnegative $f_j\in C_c^\infty(D)$ of integral
one with supports shrinking to $y$. Write
$P(e_3 f_j)=e_3 f_j-\nabla p_j$ with $\int_D p_j=0$. Then
\[
 \int_D\nabla p_j\cdot\nabla q\,\dd x=\int_D f_j\partial_3 q\,\dd x .
\]
Taking $q$ to solve $-\Delta q=\psi$ with homogeneous Neumann data
for mean-zero $\psi\in L^4(D)$ gives $\norm{p_j}_{4/3}\le C$ by duality,
since $\norm{\nabla q}_\infty\le C\norm{\psi}_4$ by $W^{2,4}$ regularity.
Away from $y$ the $p_j$ are therefore locally bounded in $C^1$ up to
the wall by the homogeneous Neumann estimates.

If $\norm{\nabla_\Sigma p_j}_{L^2(\Sigma)}$ stayed bounded along a
subsequence, the surface Poincar\'e inequality would also bound
$\norm{p_j}_{L^2(\Sigma)}$, since a patch away from $y$ fixes the constant
on each component. Choose a vector $v$ with $v\cdot n_{\rm out}(y)>0$
and $v_3\ne0$. For small $a>0$ take $q_a(x)=a^2/|x-y-av|$. It is
harmonic near $\overline D$, so, with $\dd\sigma$ denoting the surface measure on $\Sigma$,
\[
 \int_\Sigma p_j\partial_{n_{\rm out}}q_a\,\dd\sigma
 =\int_D f_j\partial_3 q_a\,\dd x
 \longrightarrow \partial_3 q_a(y)=v_3/|v|^3 .
\]
But $\norm{\nabla q_a}_{L^2(\Sigma)}\to0$ as $a\downarrow0$ by dominated
convergence, since $\dist(y+av,\Sigma)\ge ca$. This contradiction
proves that the norms diverge. The normalized traces therefore tend
to zero off $U$ in $L^2$, as required.
\end{proof}

\subsection{The cone of quadratic stresses}
Let $\mathfrak t$ consist of the rigid
motions $K=a+be_3\times x$ with $a\cdot e_3=0$ and $K\cdot n_{\rm out}=0$
on $\Sigma$. A nonzero translation cannot be tangent everywhere,
by maximizing its linear function on $\overline D$. Thus
$\dim\mathfrak t\le1$.
\begin{lemma}\label{sc:stress}
Proposition~\ref{sc:endpoint} holds if $(g(t),K)=0$ for every
$K\in\mathfrak t$ and every $t$.
\end{lemma}
\begin{proof}
In $L^2((0,S)\times B)^3$ consider the convex cone of finite sums
\[
 e_3q+\nabla p-\sum_j\RR(H^{(j)},H^{(j)}),\qquad
 H^{(j)}=P(e_3 f_j),\qquad p,q,f_j\in\mathcal D_B .
\]
Each force in the cone satisfies the conclusion. After absorbing
$\nabla p$ into the pressure, apply Lemma~\ref{sc:osc} to
$e_3q-\sum_j\RR(H^{(j)},H^{(j)})$ with
\[
 Z=\sqrt2\,\delta e_3\sum_j f_j\sin(js),\qquad
 g_\delta=e_3q+\delta^{-1}(\Dt)[Z]_\eps .
\]
Indeed $\delta^{-2}\avg{\RR(H,H)}=\sum_j\RR(H^{(j)},H^{(j)})$ by orthogonality
and $\avg{\RR(H,G)}=O(\delta^2)$. By continuous dependence of strong solutions on the force in $L^2$
from Appendix~\ref{sec:local}, it suffices to show that $g$ lies in the
closure of this cone.

Let $v$ pair nonpositively with the cone. Then $v_3=0$ and $\Div v=0$.
Taking a single $f_j=\Delta\varphi$ with $\varphi\in\mathcal D_B$ gives the
compactly supported field $W=(e_3\Delta-\nabla\partial_3)\varphi$.
Since $\RR(W,W)=\Div(W\otimes W)-\nabla(|W|^2/2)$, the distributional
symmetric gradient $E=(Dv+Dv^\top)/2$ satisfies
$\avg{E,W\otimes W}\le0$.
To test a unit direction $b$ with $0<|b\cdot e_3|<1$, let $\xi$ be
the unit vector along $e_3-(b\cdot e_3)b$. For real $a\in\mathcal D_B$
take $\varphi=-N^{-2}a e^{\mathrm iN\xi\cdot x}$. By the product rule,
\[
 e^{-\mathrm iN\xi\cdot x}W
 =a(I-\xi\otimes\xi)e_3+O_{C^1}(N^{-1})
 =a(b\cdot e_3)b+O_{C^1}(N^{-1}).
\]
The term of order $N^{-1}$ is purely imaginary after removal of the
phase. Adding the tests for the two real fields therefore gives
\[
 \Re W\otimes\Re W+\Im W\otimes\Im W
 =a^2(b\cdot e_3)^2 b\otimes b+O_{C^1}(N^{-2}).
\]
Since $E$ has order at most one, passing to the limit gives
$b^\top\avg{E,a^2}b\le0$, hence the same for every $b$ by continuity
and homogeneity. The matrix $\avg{E,a^2}$ has trace zero, so it vanishes.
Polarization with a cutoff equal to one on the support of $a$ gives $E=0$.

Now $\partial_i\partial_jv_k=\partial_iE_{jk}+\partial_jE_{ik}-\partial_kE_{ij}=0$.
Thus for almost every $t$, $v(t,\cdot)$ is the restriction to $B$
of a rigid motion $K=a+be_3\times x$ with $a\cdot e_3=0$.

To see that $K$ is tangent, take any $f\in C_c^\infty(B)$ and
$H=P(e_3 f)$. At every common Lebesgue point of the coefficients of
$v$, testing with $f$ times a time cutoff whose square approximates
a unit mass gives
\begin{equation}\label{sc:moment}
 0\le (K,\RR(H,H))=-\frac{1}{2}\int_\Sigma(K\cdot n_{\rm out})|\Tr H|^2\,\dd\sigma .
\end{equation}
The equality holds for every rigid motion $K$. Indeed $\RR(H,H)$ is
supported in $B$ and $\Div(H\otimes H)$ pairs to
zero on $D$ by tangency of $H$ and skew symmetry of $DK$.
Lemma~\ref{sc:trace} excludes a patch where $K\cdot n_{\rm out}$ is bounded
below by a positive constant. Hence $K\cdot n_{\rm out}=0$ by the divergence
theorem. Every such $v$ therefore annihilates $g$, and separation
proves the claim.
\end{proof}
\Needspace{9\baselineskip}
\subsection{The axial torque and proof of Proposition~\ref{sc:endpoint}}\label{sc:torque}
We use the interaction with the wall layer to generate torque about the axis of rotation.
\begin{proof}[Proof of Proposition~\ref{sc:endpoint}]
By Lemma~\ref{sc:stress} it remains to treat $\mathfrak t=\R K$,
where $K=e_3\times(x-x_*)$. Its flow preserves $\Sigma$ and $D$.
We use the same oscillations as in Lemma~\ref{sc:osc}, now with $Z$
independent of $\delta$. The mean of $\RR(H,H)$ has zero moment
against $K$ by \eqref{sc:moment}. We show that the mean of $\RR(H,G)$
can supply any missing moment.

Since $G$ is a harmonic gradient, $\RR(G,H)=0$. Integrating
$\RR(H,G)=\Div(H\otimes G+G\otimes H)-\nabla(H\cdot G)$ against
$K$ gives
\[
 (K,\RR(H,G))=\int_\Sigma (K\cdot h)(G\cdot n_{\rm out})\,\dd\sigma .
\]
For profiles with frequencies $\pm1$ we have
$\alpha_1^{-1}=(1-\mathrm i)\sqrt{\nu/2}$. By \eqref{eq:V} and $n_{\rm out}=-N$,
\[
 G\cdot n_{\rm out}=\Div_\Sigma\int_0^\infty V\,\dd\xi
 =-\sqrt{\nu/2}\,\Div_\Sigma(h-\partial_s h).
\]
On surface gradients the form
$\omega(h^{(1)},h^{(2)})=\int_\Sigma(K\cdot h^{(1)})\Div_\Sigma h^{(2)}\,\dd\sigma$
is skew, since rotations preserve surface measure and commute with
$\Delta_\Sigma$. Thus $(K,\RR(H,G))=\sqrt{\nu/2}\,\omega(h,\partial_s h)$.

Choose a patch disjoint from one of its rotations. Lemma~\ref{sc:trace}
gives a real field $Z^{(1)}=e_3 f$ such that $h^{(1)}=\Tr(PZ^{(1)})$ has more than half its
squared norm there. Hence $h^{(1)}$ is not invariant under rotations.
Set $Z^{(2)}=e_3(K\cdot\nabla f)$, still supported in $B$. Differentiating
the rotated Neumann potential at angle zero gives
\[
 h^{(2)}=\Tr(PZ^{(2)})=\nabla_\Sigma(K\cdot h^{(1)}),\qquad
 \omega(h^{(1)},h^{(2)})=-\norm{h^{(2)}}_{L^2(\Sigma)}^2<0 .
\]
Indeed, if $PZ^{(1)}=Z^{(1)}-\nabla p$, the potential for the rotated source
is the same rotation of $p$, since $e_3$ is fixed. Its derivative
is $K\cdot\nabla p$ for the pullback by the flow of $K$.
If $h^{(2)}=\nabla_\Sigma(K\cdot h^{(1)})=0$, then $K\cdot\nabla_\Sigma p=-K\cdot h^{(1)}$
is constant on each connected component of $\Sigma$. Since the integral of
$K\cdot\nabla_\Sigma p$ along every closed circular orbit of the rotation flow
vanishes, this constant must be zero. Hence $p|_\Sigma$ and
$h^{(1)}=-\nabla_\Sigma p$ are invariant under rotations, contradicting the
choice of $h^{(1)}$.

Multiply $Z^{(2)}$ and $h^{(2)}$ by the same negative constant so that
$\sqrt{\nu/2}\,\omega(h^{(1)},h^{(2)})=1$. With
$m(t)=-(K,g(t))$ take $\vartheta\in C_c^\infty(0,S)$ equal to one
on $\supp m$ and set
\[
 Z=\vartheta(t)Z^{(1)}\cos s+m(t)Z^{(2)}\sin s .
\]
Then $(K,\RR(H,G))=\vartheta m(\cos^2s+\sin^2s)=m$ at every phase.
Take $g_\delta$ in \eqref{sc:applied} with zero remainder. The heat
term is vertical, so $(K,g_\delta)=0$. Choose $\delta$ by
Lemma~\ref{sc:osc} for error below $\gamma/2$, then apply
Lemma~\ref{sc:stress} to this fixed force with the same tolerance.
The triangle inequality gives the assertion.
\end{proof}
\section{Control through a boundary patch}\label{sec:boundary}

\subsection{Kinematic compatibility}
Time rescaling in \eqref{eq:compat} gives the same space $\mathcal I_\Gamma$ on any interval $(0,T)$. The homogeneous Dirichlet Stokes semigroup gives $\VV(O)\subset\mathcal I_\Gamma$, and constant paths give $V_\Gamma\cap H^2(O)^d\subset\mathcal I_\Gamma$.
The annihilator argument in Section~\ref{sec:assembly} gives
\begin{equation}\label{eq:ann}
 H_\Gamma^\perp=\{\nabla q:q\in H^1(O),\ \Tr q=0\text{ a.e.\ on }\Gamma\}.
\end{equation}
Compact solenoidal tests give a gradient. Test next with stationary Stokes lifts of $f n_{\rm out}$ for mean-zero $f\in C_c^\infty(\Gamma)$ \cite[Chapter IV]{Galdi}. Green's formula gives constant trace on $\Gamma$ and the converse after subtracting that constant. These tests give density in $H_\Gamma$ of both $V_\Gamma\cap H^2$ and smooth solenoidal fields tangent off $\Gamma$. Any weakly continuous path a.e.\ in $V_\Gamma$ starts in $H_\Gamma$.

For $b\in L^2(O)^d$,
\begin{equation}\label{eq:interpolation}
 b\in\mathcal I_\Gamma\quad\Longleftrightarrow\quad
 \int_0^1\min_{z\in V_\Gamma\cap H^2}
 \big(\norm z_{H^2}^2+t^{-2}\norm{z-b}_2^2\big)\,\dd t<\infty .
\end{equation}
Necessity follows by testing with the lift and using Hardy's inequality.
Conversely, the minimizer $z(t)$ itself is a lift. Its equation is
\[
 (z-b,h)+t^2(z,h)_{H^2}=0\qquad(h\in V_\Gamma\cap H^2).
\]
The operator is coercive and depends smoothly on $t>0$, so its
inverse is smooth there. Differentiate and test with $z'$ to obtain
\[
 \norm{z'}_2^2+\norm{tz'+z}_{H^2}^2=\norm z_{H^2}^2 .
\]
Thus $z\in\EE$, and $(z-b)/t\in L^2_{t,x}$ forces $z(0)=b$.
The integral in \eqref{eq:interpolation} is therefore equivalent to
the squared quotient norm on $\mathcal I_\Gamma$, defined by minimizing
the squared $\EE$ norm in \eqref{eq:compat}. This space is complete
and embeds continuously in $V_\Gamma$ by the trace theorem.
We say that $\Gamma$ has Lipschitz edge if near every point of its relative boundary, $\Gamma$ is the epigraph of a Lipschitz function in a surface chart.

\begin{proposition}\label{prop:regularpatch}
If $\Gamma$ has Lipschitz edge in the boundary manifold, including the case of whole components, then $\mathcal I_\Gamma=V_\Gamma$. For an arbitrary relatively open $\Gamma$ in dimension three, the inclusion $\mathcal I_\Gamma\subset V_\Gamma$ can be strict when the zero trace condition is imposed a.e.\ on $\partial O\setminus\Gamma$.
\end{proposition}
We prove this proposition in Section~\ref{sec:edges}. For Lipschitz edges the two norms are therefore equivalent by the bounded inverse theorem.

Let $\mathcal S$ be the stationary Stokes lift of zero-flux data.
For $j=1,2$ we have $\norm{\mathcal S g}_{H^j}\le C\norm g_{H^{j-1/2}}$
by \cite[Chapter IV]{Galdi}. For $j=0$, let $(w,p)$ solve the homogeneous
Dirichlet Stokes problem with source $f$, unit viscosity and mean-zero
pressure. Green's formula gives
\[
 |(\mathcal S g,f)|=|\avg{g,pn_{\rm out}-\partial_{n_{\rm out}}w}|
 \le C\norm g_{H^{-1/2}}(\norm p_{H^1}+\norm w_{H^2})
 \le C\norm g_{H^{-1/2}}\norm f_2 .
\]

\subsection{Extension of the domain and control of strong solutions}\label{sec:prepare}
We prove the bound needed for Corollary~\ref{cor:costbd} at the same
time. In elapsed time allow any start $s\in[0,T/4]$ and translate the
reference accordingly. For $u_0$ in a bounded subset of
$\mathcal I_\Gamma$ take a uniformly bounded lift $b$ of
$u_0-\widehat u(s)$ by subtracting the constant lift of $\widehat u(s)$.
For positive-time smoothness use the lift constructed in Section~\ref{sec:edges} for Lipschitz edges, or the
Dirichlet Stokes evolution for $u_0\in\VV(O)$.

Enlarge $O$ to $D$ by a small outward bump in a graph patch of $\Gamma$, with $O$ below the graph and $x_d=0$ inside. Fix an open ball $B$ with $\overline B\subset D\setminus\overline O$. Extend $b,\widehat u$ by Seeley \cite{Seeley}, preserving $\EE$ and smoothness by summability of the dilation weights with all powers. From the last component of the extended reference subtract $\int_0^{x_d}\Div\widehat u(x',r)\,\dd r$ in the patch. The resulting $Y$ is solenoidal and agrees with $\widehat u$ in $O$ since the integrand vanishes there.

In \eqref{eq:prepare} take $w(0)=0$, $U=\chi b$ and $h=-(\Dt)U$.
Let $\chi$ decrease smoothly from one to zero on $[l/4,l/2]$ with $|\chi'|\le C/l$.
Since $\norm{\chi'b}_{L^1_tL^4_x}\le\norm{\chi'}_{L^1_t}\norm b_{C_tL^4_x}\le C\norm b_{\EE}$
and $\chi(\Dt)b$ is bounded in $L^2_{t,x}$, Appendix~\ref{sec:local}
bounds the linear response and $w$ in $C_tL^4_x$ uniformly for small $l$.
By \eqref{eq:prod} applied to every tensor component, including
terms with $\Div U$, the Stokes estimate gives
\[
 \norm w_{\EE_0}\le C\norm h_{L^2_{t,x}}
 +Cl^{1/8}\big(1+\norm w_{\EE_0}
        +\norm U_{C_tH^1_x}+\norm U_{L^2_tH^2_x}\big).
\]
Fix $l<\min(1,T/8)$ small enough to absorb the $w$ term. For this
fixed $l$ the entire source $h$ is bounded in $L^2_{t,x}$, so
$w(l)$ is uniformly bounded in $\VV(D)$.

Restore the pressure in \eqref{eq:prepare} and add $(\Dt)U=-h$.
In $O$, where $\Div U=0$ and $Y=\widehat u$, this gives the momentum
equation in \eqref{eq:pert} for $w+U$ with $g=0$. Thus $u=w+U+\widehat u$
solves the unforced equation from $u_0$ with zero trace off $\Gamma$.

Apply Proposition~\ref{thm:uniform} from $w(l)$ over the next $T/2$
with control in $B$, then follow the reference. Its translated
extensions have common smooth bounds, so the whole path on $O$
is uniformly bounded in $\EE$. Both paths solve the free
perturbation equation near the join since $U=0$ there. As $B$ is
disjoint from $\overline O$, restriction to $O$ preserves the unforced
equation and gives $u=\widehat u$ near $T$. The net flux vanishes by
solenoidality. Appendix~\ref{sec:local} gives smoothness for lifts
smooth at positive times. Necessity follows by time rescaling in
\eqref{eq:compat}. This proves part~(i) of Theorem~\ref{thm:bd}.

\subsection{Control from finite-energy initial data}\label{sec:weakprep}
The lower regularity at the initial time is essential for energy data. For instance, if $\overline{B_r(x_*)}\subset D$ and $J_*$ is a nonzero skew matrix, then $\mathbf 1_{B_r(x_*)}J_*(x-x_*)$ belongs to $\HH(D)$ but its tangential jump excludes it from $H^1$. By weak compactness it cannot even be the weak $L^2$ initial trace of a path bounded in $H^1$.

We use the following construction only until the first restart. Include the interior case by taking $O=D$, $\Gamma=\varnothing$, $H_\Gamma=\HH$. Put $V_*=\{v\in V_\Gamma:\Tr v\in H^{3/2}\}$. The embedding $V_*\hookrightarrow\mathcal I_\Gamma$ is continuous
for the graph norm, by lifting the trace with $\mathcal S$ and
evolving the remainder by the Dirichlet Stokes semigroup. Solve from $u_0$
\begin{equation}\label{eq:weakprep}
 \partial_t(u,\phi)+\nu(\nabla u,\nabla\phi)+(\Tr u,\Tr\phi)_{H^{3/2}}
       +(\RR(u,u),\phi)=0\qquad(\phi\in V_*).
\end{equation}
Here $(\RR(u,u),\phi)$ pairs $L^{3/2}(O)^d$ with $L^3(O)^d$ since $H^1(O)\hookrightarrow L^6(O)$. For interior tests $\Tr\phi=0$, so de Rham's lemma gives the unforced Navier--Stokes equations in $O$. The symmetric form plus the $L^2$ term defines the squared norm on $V_*$ and makes it a Hilbert space, compactly and densely embedded in $H_\Gamma$ by \eqref{eq:ann} and Section~\ref{sec:assembly}. Galerkin solutions in its eigenbasis from projected data satisfy
$\tfrac12\partial_t\norm{u_n}_2^2+\nu\norm{\nabla u_n}_2^2+\norm{\Tr u_n}_{H^{3/2}}^2=0$
by pointwise skew symmetry.

To treat both dimensions at once, write
$\RR(u,u)=\Div(u\otimes u-|u|^2 I/2)$. Integration by parts and
$H^{3/2}(\partial O)\hookrightarrow L^\infty(\partial O)$ give
\[
 |(\RR(u,u),\phi)|\le C\big(\norm u_4^2+
 \norm{\Tr u}_{L^2(\partial O)}^2\big)\norm\phi_{V_*}
 \le C\norm u_2^{2-d/2}\norm u_{H^1}^{d/2}\norm\phi_{V_*},
\]
using $\norm{\Tr u}_{L^2(\partial O)}^2\le C\norm u_2\norm u_{H^1}$.
Since the spectral projections are contractions on $V_*$, the
equations bound $\partial_t u_n$ in $L^{4/d}(0,T;V_*')$.
The compact embedding $H_\Gamma\hookrightarrow V_*'$ and
Ascoli's theorem give convergence along a subsequence in $C_tV_*'$
and hence in $C_w([0,T];H_\Gamma)$ by the energy bound.
By $\norm z_2^2\le\norm z_{V_*'}\norm z_{V_*}$ we have strong
convergence in $L^2_{t,x}$, hence in $L^2_tL^4_x$ by interpolation.
This suffices to pair with the weakly convergent gradients in
\eqref{eq:weakprep}. Lower semicontinuity gives the energy inequality
from zero and almost every time, using strong $L^2_x$ convergence
there along a subsequence. Weak continuity then gives strong attainment
of $u_0$. In dimension two, $u\in L^2_tV_*$ and $u_t\in L^2_tV_*'$
give $u\in C_tH_\Gamma$ and allow testing directly with $u$, yielding
the energy equality for all times.

For the boundary problem, given $t_1\in(0,T)$ choose $s\in(0,t_1)$ with $u(s)\in V_*\subset\mathcal I_\Gamma$
at which the energy inequality restarts. Apply Theorem~\ref{thm:bd}\textup{(i)} on $[s,T]$.
The traces agree at $s$, so no measure arises at the join. This proves part~\textup{(ii)}.
For $O=D$ and $\Gamma=\varnothing$, this gives the free Leray--Hopf
solution used in Theorem~\ref{thm:join}. For Corollary~\ref{cor:density},
add $((u\cdot\nabla)Y+(Y\cdot\nabla)u,\phi)$ to the left of
\eqref{eq:weakprep}. Since $\Div Y=0$ and $u$ has zero trace,
$((Y\cdot\nabla)u,u)=0$, while
$|((u\cdot\nabla)Y,u)|\le\norm{DY}_\infty\norm u_2^2$.
Gronwall gives the energy bounds, and the same compactness argument applies.

In Theorem~\ref{thm:bd}\textup{(ii)}, $\Tr u\in L^2(0,T;H^{1/2}(\partial O)^d)$ and the energy flux across $\Gamma$ need not vanish. By Green's formula and $u\in C_w([0,T];H_\Gamma)$, the normal trace belongs to $C_w([0,T];H^{-1/2}(\partial O))$ and has zero net flux at every time.

\begin{corollary}\label{cor:costbd}
Fix $O,\nu,T,\Gamma$ and the smooth target of Theorem~\ref{thm:bd}.
On bounded subsets of $\mathcal I_\Gamma$ one can bound
$\norm u_{\EE((0,T),O)}$ uniformly in part~(i) of Theorem~\ref{thm:bd}.
For any fixed $t_1\in(0,T)$, on bounded subsets of $H_\Gamma$ one can bound
$\norm{\Tr u}_{L^2(0,T;H^{3/2}(\partial O))}$ uniformly in part~(ii)
of Theorem~\ref{thm:bd}, where the bound may depend on $t_1$. The trace includes
the zero extension from the patch to the wall.
\end{corollary}
\begin{proof}
Section~\ref{sec:prepare} gives the first bound uniformly for starts
up to $T/4$. For the second, the energy inequality for
\eqref{eq:weakprep} bounds $\int\norm u_{V_*}^2\,\dd t$.
Choose a restart time $s\in(0,\min\{t_1,T/4\})$ at which
$\norm{u(s)}_{V_*}^2$ is at most twice the average of $\norm u_{V_*}^2$ over this interval.
The embedding $V_*\hookrightarrow\mathcal I_\Gamma$ and the first
bound control the remaining trace by the $H^2$ trace theorem.
The boundary trace on $(0,s)$ is already bounded by \eqref{eq:weakprep}.
\end{proof}

\paragraph{Boundary targets with one smooth interval.}
Let $\widehat u\in C_w([0,T];H_\Gamma)\cap L^2(0,T;V_\Gamma)$
solve the unforced equation in distributions on $(0,T)\times O$.
Assume that $\widehat u$ is smooth up to the boundary on some
$[p,q]\subset(0,T)$ with $p<q$. From any $u_0\in H_\Gamma$ reach
zero by $p$ using part~(ii) of Theorem~\ref{thm:bd}. Apply part~(i) of Theorem~\ref{thm:bd}
on $[p,q]$ from zero and follow $\widehat u$ on $[q,T]$.
The velocities agree at both joins, so no time boundary terms remain
in the solenoidal weak formulation. This gives an unforced path in
$C_w([0,T];H_\Gamma)\cap L^2(0,T;V_\Gamma)$ attaining $u_0$ strongly
in $L^2$. Its regularity after $q$ is that of the given target.
If $u_0\in\mathcal I_\Gamma$ and $\widehat u\in\EE((q,T),O)$,
use part~(i) of Theorem~\ref{thm:bd} also on $[0,p]$. The matching $H^1$ traces
give a path in $\EE((0,T),O)$.

The energy space alone does not supply a smooth interval for boundary
targets. For $\Gamma=\partial O$, take a continuous nowhere
differentiable $f$ and put $\widehat u(t,x)=f(t)e_1$ with
distributional pressure $-f'(t)x_1$. This target has no smooth interval,
yet it is reachable from rest. For a smooth cutoff $\eta$ equal to zero
near $0$ and one near $T$, the velocity $\eta f e_1$ and pressure
$-(\eta f)'x_1$ solve the unforced equation.

\subsection{Boundary patches with regular and irregular edges}\label{sec:edges}
\begin{proof}[Proof of Proposition~\ref{prop:regularpatch}]
Suppose first that the edge is Lipschitz.
For $b\in V_\Gamma$, smooth its trace $g_0=\Tr b$ in surface charts at scale
$\sqrt t$ after a partition of unity. Use a smooth compactly supported
kernel of mass one and zero first moments. Near a Lipschitz graph
$x_n=\varphi(x')$, $n=d-1$, with $\Gamma$ above it, take
$\kappa=2\varrho-2^{-n}\varrho(\cdot/2)$ for a unit-mass bump inside
$h_n>\operatorname{Lip}(\varphi)|h'|$. Translation by any such $h$
moves the closed epigraph into its interior. Thus the smoothed traces
are supported in $\Gamma$ for small positive times.

Since $\nabla\widehat\kappa(0)=0$, the multiplier
$m_t(\eta)=\widehat\kappa(\sqrt t\,\eta)$ satisfies
\[
 |m_t|+(1+|\eta|^2)^{-1}|\partial_t m_t|\le C(1+\sqrt t|\eta|)^{-2},
 \qquad \int_0^1(1+\sqrt t|\eta|)^{-4}\,\dd t\le C(1+|\eta|^2)^{-1}.
\]
Subtract the flux times a fixed unit-flux field in $C_c^\infty(\Gamma)^d$.
By Plancherel the resulting path $g$ is bounded in
$H^1_t H^{-1/2}\cap L^2_t H^{3/2}$ by $C\norm{g_0}_{H^{1/2}}$,
and converges to $g_0$ in $H^{1/2}$ since $g_0$ has zero flux.
Hence $\mathcal S g(t)+e^{-\nu t A_O}(b-\mathcal S g_0)$,
with $A_O$ the Dirichlet Stokes operator, is the required bounded lift
after rescaling time.

We now show what can fail without this assumption.
In a surface chart in dimension three take $K$ to be the middle-thirds
Cantor set times $[0,1]$. This set has zero surface measure and carries a probability measure
$\mu\in H^{-1/2}$. Indeed the Cantor staircase, extended by constants,
has H\"older exponent $\log 2/\log 3>1/2$, hence is locally $H^{1/2}$.
Take its distributional derivative in the first variable and multiply
by a smooth probability density compactly supported in $(0,1)$ in the
second variable.

Remove $K$ and closed coordinate disks $D_j$ from $\partial O$ to
form $\Gamma$. Choose the centers accumulating precisely on $K$,
with radii $r_j<4^{-j}$ and the doubled disks disjoint and off $K$.
Indeed, approach a countable dense subset of $K$ with each point
repeated infinitely often, avoiding the finitely many preceding
doubled disks, all at positive distance from $K$.

Every continuous trace vanishing a.e.\ on the disks vanishes on $K$.
Hence for a smooth tangent field $e$ of unit length near $K$,
$\avg{\mu,e\cdot\Tr b}=0$ for $b\in\mathcal I_\Gamma$.
Indeed this holds a.e.\ in time along a lift by $H^{3/2}\hookrightarrow
C^0$, then at zero by $H^1$ continuity. It persists under weak $L^2$
limits of $H^1$-bounded sequences by weak compactness.

Take scaled cutoffs $\chi_j$ equal to one on $D_j$ with support in $2D_j$.
Since $\norm{\chi_j}_{H^{1/2}}\le C r_j^{1/2}\le C2^{-j}$, the series in
$g=(1-\sum_j\chi_j)e$ converges in $H^{1/2}$ and $g=0$ a.e.\ off $\Gamma$.
Each cutoff vanishes near $K$, so continuity of the pairing gives
$\avg{\mu,e\cdot g}=1$. Thus $\mathcal Sg\in V_\Gamma\setminus\mathcal I_\Gamma$.
Removing $K$ alone leaves $\mathcal S e$ admissible by constant
extension, illustrating the a.e.\ convention in Theorem~\ref{thm:bd}.
\end{proof}

\Needspace{9\baselineskip}
\subsection{The two ends of a rectangle}\label{sec:rect}
We apply Theorem~\ref{thm:bd} on a smooth domain extending beyond the two controlled ends. This avoids imposing any compatibility condition at the corners.
\begin{corollary}\label{cor:rect}
Let $O=(0,L)\times(-1,1)$ and let $\Gamma$ consist of its two open vertical ends. Every solenoidal $L^2$ initial velocity with weak normal trace zero on the horizontal sides can be driven to rest before any $T>0$, with no body force and no slip along the horizontal sides. The solution is in $C([0,T];L^2)\cap L^2_t H^1_x$. There is no restriction on the initial horizontal flux.
\end{corollary}
\begin{proof}
By simple connectivity write $u_0=\nabla^\perp\psi=(-\partial_2\psi,\partial_1\psi)$ with $\psi\in H^1(O)$. The trace of $\psi$ has zero tangential derivative on each horizontal side, hence is constant there. The constants may differ. Reflect $\psi$ evenly across the ends and round the strip beyond the rectangle. The rotated gradient has zero normal trace on open arcs containing the closed horizontal sides. Take $\Gamma$ to be the complement of these closed sides. A cutoff in the arcs equal to one near the sides gives zero normal pairing in \eqref{eq:ann}. Apply part~(ii) of Theorem~\ref{thm:bd} with zero reference and restrict to $O$.
\end{proof}

\appendix
\section{Strong solution estimates and local exact controllability}\label{sec:local}
\subsection{Strong solution estimates}
We use the standard Dirichlet Stokes estimates on smooth bounded domains
\[
 \norm{A^{1/2}w}_2=\norm{\nabla w}_2,\qquad
 \norm{w}_{H^2}\le C\norm{Aw}_2,\qquad
 \norm{e^{-\nu t A}P b}_4\le C\norm{b}_4 \quad(0<t\le T)
\]
and smooth Neumann regularity for $P$ (see e.g.\ \cite{Giga,Sohr}). Let $I$ be an interval of length $l$ in $[0,T]$.

Testing $w_t+\nu Aw=P h$ with $Aw$ and using the equation bounds $\norm w_{\EE_0}$ by $C(\norm{w(\inf I)}_\VV+\norm h_{L^2_{t,x}})$ uniformly on subintervals of $[0,T]$. First-order terms with bounded coefficients are allowed by Young's inequality and Gronwall. For $u,z\in\EE$, H\"older, $H^1\hookrightarrow L^6$ and interpolation give
\begin{equation}\label{eq:prod}
 \norm{u\cdot\nabla z}_{L^2_{t,x}}\le C
 \min\big\{\norm u_{L^\infty_t L^3_x},l^{1/8}\norm u_{L^\infty_t L^4_x}\big\}
 \big(\norm z_{C_t H^1_x}+\norm z_{L^2_t H^2_x}\big).
\end{equation}
Indeed $\norm{\nabla z}_4\le C\norm z_{H^1}^{1/4}\norm z_{H^2}^{3/4}$. The second bound gives local strong solvability by contraction, also for divergence form with an $\EE$ lift. Bounded $L^\infty_tL^4_x$ suffices for continuation by absorption on short intervals.

For $U\in\EE$ of arbitrary divergence let $w\in\EE_0$ solve in elapsed time
\begin{equation}\label{eq:prepare}
 w_t+\nu Aw=P\big(h-\Div((w+U+Y)\otimes(w+U+Y)-Y\otimes Y)\big).
\end{equation}
On subintervals where $\norm{w+U}_{C_tL^4_x}$ stays bounded,
\[
 w(t)=e^{-\nu tA}w(0)+\int_0^t e^{-\nu(t-s)A}Ph(s)\,\dd s
       +O_{L^4}\big(l^{1/8}(\norm{w+U}_{C_tL^4_x}+\norm{w+U}_{C_tL^4_x}^2)\big).
\]
Indeed $\norm{A^{-1/2}P\Div}_{L^2\to L^2}\le1$ by duality. Spectral calculus and $\norm w_4\le C\norm w_2^{1/4}\norm w_\VV^{3/4}$ give $L^2$ to $L^4$ bounds $Ct^{-3/8}$ and $Ct^{-7/8}$ for $e^{-\nu tA}P$ and $e^{-\nu tA}P\Div$. Their $L^2_t$ and $L^1_t$ norms are $O(l^{1/8})$ and the tensor has $L^2$ norm bounded by $C(\norm{w+U}_4+\norm{w+U}_4^2)$. If $U$ and the linear response are bounded in $C_tL^4_x$, continuity bounds $w$ there for small $l$ by twice the sum of these bounds plus one.

\paragraph{Stability and smoothing.}
Write a projected equation after subtraction of its lift as $w_t=F(t,w)$, including $-\nu Aw$ in $F$. At a strong solution the linearization of
$(w_t-F(t,w),w(\inf I))$ maps $\EE_0$ isomorphically onto $L^2_t\HH\times\VV$ by absorbing cross terms on short pieces. The implicit function theorem gives smooth dependence on compatible $\VV$ data, $L^2_{t,x}$ forces, bounded lower-order coefficients and $\EE$ lifts since the map is polynomial.

For smooth coefficients, lift and force extended past the endpoint,
replace $F(t,w)$ by $\lambda F(\lambda t,w)$ in elapsed time.
The solution depends smoothly on $\lambda$ near one and equals $w(\lambda t)$
for $\lambda\le1$. Thus $t^j\partial_t^jw\in\EE_0$ for all $j$, so away
from zero all time derivatives lie in $H^1_tH^2_x$. If they lie in $C_tH^k_x$ for $k\ge2$, the differentiated convection terms
lie in $C_tH^{k-1}_x$ since $H^k$ is an algebra. Stokes regularity then
puts all time derivatives in $C_tH^{k+1}_x$ \cite{Sohr,Temam}.

On each time interval bounded away from zero, these estimates are uniform on bounded $\EE_0$
sets with common smooth bounds on the prescribed fields. Indeed the
same subdivision bounds the inverse linearization, which at each
differentiation acts on terms bounded by \eqref{eq:prod} and the
preceding orders. For \eqref{eq:pert} with bounded $\VV$ data
and backgrounds as in Proposition~\ref{thm:uniform}, contraction on a
ball of twice the linear bound gives a common lifetime with
$\norm w_{\EE_0}\le C(\norm{w(0)}_\VV+\norm g_{L^2_{t,x}})$ for
bounded forces in $L^2_{t,x}$.

\subsection{Smooth local controls}\label{sec:final}
\begin{proof}[Proof of Lemma~\ref{lem:small}]
On an interval of small length $l$ the linearization of \eqref{eq:pert}
at zero can be driven from $v_0\in\VV$ to zero by the end of the
middle third, using a force $f$ supported
in that third and in a fixed closed ball $\overline{B'}\subset B$, with
\begin{equation}\label{eq:obs}
 \norm f_{L^2_{t,x}}\le e^{C/l^4}\norm{v_0}_\VV .
\end{equation}
Apply \cite[Theorem~1.1, (4)--(8)]{FCshort} (see also \cite{FClong})
to the homogeneous adjoint $\varphi$ on this third with observation in $B'$.
For $L=\nu l/3$, $\overline y=Y/\nu$ satisfies (5) uniformly with spatial
exponent two and no boundary restriction. In \cite[(6)]{FCshort} take $m=5$ and $\eta_0\in C^2(\overline D)$ positive in $D$, zero on $\Sigma$, with all critical points in $B'$. Thus $\xi=e^{\lambda(5\norm{\eta_0}_\infty+\eta_0)}/[\sigma(L-\sigma)]^4$ and $\alpha+\xi=e^{25\lambda\norm{\eta_0}_\infty/4}/[\sigma(L-\sigma)]^4$ for $0<\sigma<L$. Write $\widehat\alpha=\min_{\overline D}\alpha$, $\alpha^*=\max_{\overline D}\alpha$, $\widehat\xi=\max_{\overline D}\xi$. Take $\lambda$ uniformly
large with $\widehat\alpha/\alpha^*>7/8$ and $s=C_0L^4$ with $C_0$ large.
Then $(s\widehat\xi)^{16}e^{-8s\widehat\alpha+6s\alpha^*}\le
C(s\alpha^*)^{16}e^{-s\alpha^*}\le C$, while $(s\xi)^3e^{-2s\alpha}\ge e^{-C/l^4}$
on the central half. Averaging the backward energy estimate there gives
$\norm{\varphi(l/3)}_2^2\le e^{C/l^4}\int_{l/3}^{2l/3}\norm{\varphi(t)}_{L^2(B')}^2\,\dd t$
in elapsed physical time. Duality and free evolution on the first third give \eqref{eq:obs}.

We now smooth the controls and iterate.
Starting at $a$, take adjacent intervals of lengths $l=n^{-2}$,
$n\ge n_0$, with sum less than $T-a$. On each interval let $\delta_n$
be the incoming $\VV$ norm. Convolve the zero extension of $f$ in
space and time with a smooth mollifier of radius $\eta=e^{-2n^9}$.
For large $n_0$ the result $g$ is supported in the middle half and
in a fixed compact subset of $B$.

Compare the linear solution $z$ for $f$ with the nonlinear solution
$v$ for $g$ from the same datum. By \eqref{eq:obs}, the Stokes estimate
and \eqref{eq:prod}, both $\EE_0$ norms are bounded by $F=e^{Cn^8}\delta_n$
when $F$ is small. Testing the difference equation for $w=v-z$ with
$e^{-\mu t}w$ for fixed large $\mu$ absorbs the background terms and gives
\[
 \int\norm w_\VV^2\,\dd t
 \le C\left|\int e^{-\mu t}(g-f,w)\,\dd t\right|+CF^4
 \le C(\eta F^2+F^4).
\]
Indeed, the convection of $v$ is $O(F^2)$ in $L^2_{t,x}$. Moving the
convolution to the test field produces an error of at most $C\eta F$ in $L^2$ on
$\supp f$ by the $H^1$ translation estimate in space and time.

Since $z$ vanishes from the end of the middle third, $w=v$ on the
last quarter. Choose a time there at which $\norm w_\VV^2$ does not exceed its average over the quarter.
Starting at this time, we apply the estimate at the end of Appendix~\ref{sec:local}.1 to $v$ with $g=0$ and obtain
$\delta_{n+1}\le C l^{-1/2}(\sqrt\eta+F)F$. The mollifier has $H^m$ norm
$O_m(\eta^{-m-(d+1)/2})$. Thus, increasing $C$ if necessary,
\begin{equation}\label{eq:iteration}
 \delta_{n+1}\le e^{Cn^8}(e^{-n^9}+\delta_n)\delta_n,\qquad
 \norm g_{C^m}\le e^{C_m n^9}\delta_n .
\end{equation}
For large $n_0$, $\delta_n\le e^{-n^9}$ ensures $F$ is small and implies
$\delta_{n+1}\le e^{-n^9/2}\delta_n\le e^{-(n+1)^9}$.
Hence \eqref{eq:iteration} gives
$\delta_n\le C_{n_0}e^{-c_0 n^{10}}\delta_{n_0}$ for a constant $c_0>0$ and small initial data.
The $\EE_0$ bounds and every $C^m$ bound are summable. The velocities
match and tend to zero in $\VV$, and the controls extended by zero
sum to a smooth function with compact support in $(a,T)\times B$.
We continue by zero after the accumulation time.

Finally set $h=U=0$ in \eqref{eq:prepare}. Small $L^4$ data give a
uniform $C_tL^4_x$ bound on a fixed short interval of length $l<T/6$.
Since the initial $L^2$ norm is small, the energy inequality gives
$\norm{v(s)}_\VV\le C l^{-1/2}\norm{v(t_0)}_2$ at some $s\in(t_0,t_0+l)$. Stability at zero up
to $T/2$ follows uniformly from the linear bound and \eqref{eq:prod}.
\end{proof}

\section{Energy transfer without continuation of strong solutions}\label{sec:transfer}
Lemma~\ref{lem:average} needs only a $\VV'$ bound on the residual.
A single wall correction therefore suffices here.

Fix $0<\tau\le1$, smooth solenoidal $Y$, $b\in\HH$, $M_0$ as in \eqref{eq:M0} and $f\in C_c^\infty((0,\tau)\times B)^d$. For $U\in C([0,\tau];\VV)\cap H^1(0,\tau;\HH)$ let $R_0$ be its residual in \eqref{eq:slow} with $M=M_0$, where $\avg{-\Delta U,\phi}=(\nabla U,\nabla\phi)$ for $\phi\in\VV$. For each $\rho$ fix the profiles of Proposition~\ref{prop:spatial} before varying $\eps$.

\begin{proposition}\label{prop:energy}
With initial value $b$, $P\NN_\eps(v)=0$ admits Dirichlet Galerkin limits $v_{\rho,\eps}\in C_w([0,\tau];\HH)\cap L^2_t\VV$ satisfying the energy inequality with linear terms. For any such family, with the above data fixed and $C=C(D,\nu)$,
\begin{equation}\label{eq:transfer}
 \begin{aligned}
 &\limsup_{\rho\downarrow0}\ \limsup_{\eps\downarrow0}
       \norm{v_{\rho,\eps}(\tau)-U(\tau)}_2^2\\
 &\quad\le C\exp\left(C\int_0^\tau\big(\norm{DM_0}_\infty+
 \norm{U+Y}_\infty^2\big)\dd t\right)
 \left(\norm{b-U(0)}_2^2+\norm{R_0}_{L^2_t\VV'}^2\right).
 \end{aligned}
\end{equation}
If $\norm{U+Y}_4^8$ is integrable on $(0,\tau)$, it may replace $\norm{U+Y}_\infty^2$ in \eqref{eq:transfer}.
\end{proposition}
\begin{proof}
Apply Section~\ref{sec:weakprep} at fixed $\rho,\eps$. The extra
power in \eqref{eq:pert} is
$(f+(\Dt)\ell_\eps+\RR(\ell_\eps,Y),v)-((v\cdot\nabla)Y,v)$
by skew symmetry. Gronwall gives the energy bounds, and strong
$L^2_{t,x}$ convergence passes this power to the limit. The resulting
$L^2$ force has compact support in $(0,\tau)\times B$.

Smooth the constant extension of $U$ in time and truncate in the Stokes
basis to approximate $U$ in $C_t\VV\cap H^1_t\HH$. In Section~\ref{sec:wallcalc}
subtract $E_1W(0)$ from this sum to obtain $a$, with
$\norm{E_1W(0)}_{C^1_tC^2_x}=O(\rho^2)$.
One correction gives \eqref{eq:hardycoef} and leaves $\zeta_\eps$ equal
to the sum near both ends. By \eqref{eq:both} and Hardy's inequality
the layer contributes $O_*(\eps^{-1}\norm{r e^{-c_*r/\eps}}_2)=O_*(\sqrt\eps)$
in $\VV'$. Let $\eps\downarrow0$, then $\rho\downarrow0$, then remove
the approximation without changing the solutions. Thus $a\to U$ in
$C_tH^1_x\cap H^1_tL^2_x$ and $R\to R_0$ in $L^2_t\VV'$ by \eqref{eq:cost}
and convergence of the convection tensor in $C_tL^2_x$.
In \eqref{eq:averagebound} split with $U$ or $-Y$, respectively, using
$a\to U$ in $C_tL^4_x$.
\end{proof}

For $Y=0$, \eqref{eq:transfer} thus bounds the infimum of $\norm{v(\tau)-U(\tau)}_2^2$ over Leray--Hopf solutions from $b$ with $L^2$ forces supported in $B$.

For a general background $Y$ and a smooth compactly supported solenoidal $c$, fix $M_0,f$ from Lemma~\ref{lem:slow} independently of the smooth datum $b'\in\VV$. Use $U=a^0\in\EE_0$ from $b'$ to compare with the same solutions from $b$. Then $R_0=0$, $U(\tau)\to b'+c$ in $L^4$ and $\int_0^\tau\norm{U+Y}_4^8\,\dd t=O_{b'}(\tau)$ by the uniform $L^4$ bound. Since $\int_0^\tau\norm{DM_0}_\infty\,\dd t=\int_0^1\norm{DX}_\infty\,\dd\sigma$, the $L^4$ version of \eqref{eq:transfer} gives
\[
 \limsup_{\tau\downarrow0}\limsup_{\rho\downarrow0}\limsup_{\eps\downarrow0}
 \norm{v_{\rho,\eps}(\tau)-b-c}_2\le C_X\norm{b-b'}_2 .
\]
Let $b'\to b$ in $\HH$ by density.

To complete the control for any $Y$, approximate $-b$ in $L^2$ by $c$ and choose
$\tau<T/6$, then $\rho,\eps$, to make $\norm{v(\tau)}_2$ small.
Restart freely at $\tau$. Since $|((v\cdot\nabla)Y,v)|\le
\norm{DY}_\infty\norm v_2^2$, the energy inequality and Gronwall give
\[
 \int_{T/6}^{T/3}\norm v_\VV^2\,\dd t\le C\norm{v(\tau)}_2^2 .
\]
At a good time in this interval with small $\VV$ norm, apply
Lemma~\ref{lem:small} to evolve $v$ freely to $T/2$ and then drive
it to zero. The energy inequalities add at both joins.

For interior control let $Y=\widehat u$ be a smooth free solution on $[0,T]$
with zero trace on $\Sigma$ and set $b=u_0-Y(0)$.
Testing \eqref{eq:pert} with $Y$ and the free equation with $v$ gives
\[
 \partial_t(v,Y)+2\nu(\nabla v,\nabla Y)=(g,Y)+((v\cdot\nabla)Y,v).
\]
Adding this identity and the energy equality for $Y$ to the inequality
for $v$ cancels the last term and gives the Leray--Hopf inequality for $v+Y$.

For Theorem~\ref{thm:bd}\textup{(ii)}, finish the preparation in Sections~\ref{sec:weakprep}
and~\ref{sec:prepare} before $t_1/2$. Use the remaining time up to $t_1$ to drive
the perturbation to zero, then follow the smooth reference. The force acts outside
$\overline O$, so restriction to $O$ and Section~\ref{sec:rect} apply.

\section*{Acknowledgments}
The authors used OpenAI's ChatGPT and Codex to assist with literature search,
proof exploration, and manuscript editing. All mathematical arguments and the
final text were independently verified by the authors, who take full
responsibility for all content.

The Lean~4 formalization accompanying this paper is available at
\url{https://github.com/liuzhaobo-site/noslip-ns-lean}.

\end{document}